\documentclass[11pt]{amsart}

\usepackage[colorlinks=true,citecolor=black!60!green,linkcolor=black!60!red,filecolor=black!60!cyan,urlcolor=black!60!magenta]{hyperref}
\usepackage[text={6.1in,8.5in},centering]{geometry}
\usepackage{amssymb,amsmath,amsthm,mathtools,extpfeil,mathscinet,MnSymbol}
\usepackage[all,cmtip]{xy}
\usepackage{tikz}
\usepackage{esint}
\usepackage[shortlabels]{enumitem}
\usepackage[shortcuts]{extdash}

\usetikzlibrary{patterns,cd}

\makeatletter
\newtheorem*{rep@theorem}{\rep@title}
\newcommand{\newreptheorem}[2]{%
\newenvironment{rep#1}[1]{%
 \def\rep@title{#2 \ref{##1}}%
 \begin{rep@theorem}}%
 {\end{rep@theorem}}}
\makeatother

\newtheorem{thm}{Theorem}
\newreptheorem{thm}{Theorem}
\newtheorem*{thm*}{Theorem}
\newtheorem*{lem*}{Lemma}
\newtheorem{thmA}{Theorem}

\newtheorem{lem}[thm]{Lemma}
\newtheorem{lemma}[thm]{Lemma}
\newtheorem{prop}[thm]{Proposition}
\newtheorem*{prop*}{Proposition}

\newreptheorem{cor}{Corollary}

\theoremstyle{definition}
\newtheorem{defn}[thm]{Definition}
\newtheorem{rmk}[thm]{Remark}
\newtheorem{remark}[thm]{Remark}
\newtheorem{question}[thm]{Question}

\numberwithin{thm}{section}

\DeclareMathOperator{\id}{id}

\DeclareMathOperator{\vol}{vol}

\DeclareMathOperator{\supp}{supp}

\DeclareMathOperator{\Lip}{Lip}
\DeclareMathOperator{\Hom}{Hom}
\DeclareMathOperator{\Dil}{Dil}
\DeclareMathOperator{\Prim}{Prim}
\newcommand{\ph}{\varphi}
\newcommand{\epsi}{\varepsilon}

\newcommand{\QQ}{\mathbb{Q}}

\newcommand{\ZZ}{\mathbb{Z}}
\newcommand{\R}{\mathbb{R}}
\newcommand{\RR}{\mathbb{R}}
\newcommand{\HH}{\mathbb{H}}

\newcommand{\ud}{\,d}
\newcommand{\one}{\mathbf{1}}
\newcommand{\tI}{\mathtt{I}}
\newcommand{\tJ}{\mathbb{D}}

\begin{document}
\title{Ergodic maps do not preserve secondary cohomology operations}
\author[F.~Manin]{Fedor Manin}
\author[R.~Young]{Robert Young}
\address[F.~Manin]{Department of Mathematics, University of Toronto, ON, Canada}
\email{manin@math.toronto.edu}
\address[R.~Young]{Courant Institute of Mathematical Sciences, New York University, NY, USA}
\email{ryoung@cims.nyu.edu}
\begin{abstract}
    Recent work of Antonelli and Young shows that a certain class of maps between nilpotent Lie groups, which they called \emph{ergodic}, induces well-defined homomorphisms between their cohomology rings.  We show that these homomorphisms need not preserve secondary cohomology operations, even when the ergodic map is a quasi-isometric embedding.  A similar construction gives the first example of a non-formal Gromov-elliptic space, answering a question of Berdnikov, Guth and Manin.
\end{abstract}
\maketitle

\section{Introduction}

The quasi-isometric rigidity of nilpotent groups is a long-standing open question: are two quasi-isometric simply connected nilpotent Lie groups always isomorphic?  Somewhat less ambitiously, one can ask what algebraic structure is preserved by quasi-isometry.  Pansu \cite{Pansu} showed that quasi-isometries preserve the asymptotic cone.  Shalom \cite{Shalom} showed that (for groups with lattices) they preserve the cohomology groups, and Sauer \cite{Sauer} improved this to preserving the cohomology ring.  Gotfredsen and Kyed \cite{GK} extended this result to groups without lattices.  From here, to show quasi-isometric rigidity, it would suffice to show that all higher real cohomology operations are also preserved.

More recently, Antonelli and Young \cite{AY} reproved the results of Sauer and Gotfredsen--Kyed using a new and more geometric technique.  Essentially, they split the proof into two steps.  The first is to show that, given a Lipschitz map $f$ between nilpotent groups $G$ and $H$, one can construct an ``ergodic'' map which looks indistinguishable from it on certain arbitrarily large balls.  If $f$ is a quasi-isometric embedding or quasi-isometry, then so is the resulting ergodic map.  The second is to show that every ergodic map induces a well-defined homomorphism on cohomology rings, which is surjective if the map is a quasi-isometric embedding, and therefore an isomorphism if the map is a quasi-isometry.

Similar results can be obtained for other classes of maps.  For example, one says that a Lipschitz map $f:G \to M$, where $M$ is any oriented Riemannian manifold of the same dimension as $G$, has \emph{positive asymptotic degree} if
\[\limsup_{R \to \infty} \fint_{B_R(G)} f^*d\vol_M>0.\]
We refer to a Lipschitz map with positive asymptotic degree as a \emph{wrapping map} for short.  If $M$ is either another nilpotent Lie group or a closed manifold, then given a wrapping map, one can find an ergodic wrapping map.  Moreover, the homomorphism on cohomology induced by an ergodic wrapping map is injective.

In this paper we give two examples to show that such a homomorphism need not preserve secondary cohomology operations.  These examples are not quasi-isometries; in fact, the new AI-generated papers \cite{hexagon1,hexagon2} show that nilpotent groups are indeed quasi-isometrically rigid.  Nevertheless, they pour some cold water on the strategy of proving quasi-isometric rigidity via preservation of higher cohomology operations, and indeed the new results do not seem to use higher cohomology operations or rational homotopy theory.

\subsection{Main results}
The first example we construct is a geometric embedding of a plane into a nilpotent group.  Recall that the \emph{central product} of two nilpotent groups $G$ and $H$, written $G \times_Z H$, is their cartesian product modulo an identification of their centers.  When $Z(G)$ and $Z(H)$ have rank one, this notation is essentially unambiguous.
\begin{thmA} \label{main:emb}
    There is an ergodic Lipschitz map
    \[\RR^2 \to \HH \times_Z J^2(\RR^2)\]
    whose induced map on cohomology is surjective and does not preserve secondary cohomology operations.  Here $\HH$ is the Heisenberg group and $J^2(\RR^2)$ is the space of $2$-jets of maps $\RR^2 \to \RR$, with the $3$-step Carnot group structure defined by Warhurst \cite{Warh}.
\end{thmA}
\begin{rmk}
\begin{enumerate}[(a)]
    \item While this map is not a quasi-isometric embedding, its graph is, and has the same property.
    \item The map of Theorem \ref{main:emb} is not sublinearly close to a homomorphism.  In fact, the asymptotic cone of $\HH \times_Z J^2(\RR^2)$ is $\RR^2 \times J^2(\RR^2)$, and the map induces the inclusion of the $\RR^2$ factor on the level of asymptotic cones, but this inclusion is not the scaling limit of any homomorphism $\RR^2 \to \HH \times_Z J^2(\RR^2)$.
    \item After postcomposing with the quotient by $\HH$, one obtains an ergodic map from $\RR^2$ to the two-step Carnot group $J^2(\RR^2)/Z(J^2(\RR^2))$ whose induced map on cohomology also does not preserve secondary operations.  Indeed, this map induces the zero map on $H^1$ and between asymptotic cones but a nonzero map on $H^2$.
\end{enumerate}
\end{rmk}
Our second example is a wrapping map to a simply connected space.  The \emph{hyperheisenberg manifold} is the $7$-dimensional smooth manifold $M$ obtained as the pullback
\[\xymatrixcolsep{4pc}\xymatrix{
  M \ar[r] \ar[d]^p & S^7 \ar[d]^{\text{Hopf fibration}} \\
  S^2 \times S^2 \ar[r]^-{\text{degree 1}} & S^4.
}\]
\begin{thmA} \label{main:wrap}
    There is an ergodic wrapping map $f:\RR^7 \to M$.
\end{thmA}
Since it is a wrapping map, this map induces an injection on the cohomology ring.  However, $\RR^7$ viewed as a Lie group has no nontrivial higher cohomology operations, whereas the $5$-dimensional cohomology classes of $M$ are triple Massey products of two-dimensional classes.  Thus $f$ does not preserve Massey products.

Closed $n$-manifolds that admit a wrapping map from $\RR^n$ were called \emph{elliptic} by Gromov \cite[2.41]{GrMS}.  The question of whether the hyperheisenberg manifold or another non-formal simply connected manifold is Gromov-elliptic was previously asked in \cite[Question~1.3]{BeGM} and \cite[\S1.7(2)]{MP}.  We can now ask how general this phenomenon is.  For example:
\begin{question}
    Is there a simply connected $n$-manifold $M$ such that $H^*(M;\RR)$ embeds in $\Lambda^*\RR^n$, but $M$ is not Gromov-elliptic?  What classes of non-formal manifolds admitting such an embedding are Gromov-elliptic?  For example, does it suffice for $M$ to be coformal?
\end{question}

\subsection{Overview of the constructions}
The two constructions follow the same basic outline.  Instead of constructing a map on all of $\RR^d$, we construct $C$-Lipschitz maps $f_n$, for a uniform constant $C$, on cubes $Q_n$ of side length $\sim 2^n$ for every $n$ which extend each other and contain larger and larger balls around the origin.  The desired $f$ is then a limit of the $f_n$.

We build $f_n$ by stitching together $2^d$ copies of $f_{n-1}$.  That is, $f_n$ is equal to $f_{n-1}$ on a set of $2^d$ sub-cubes, and the difficult part is to specify the map in between these sub-cubes.  What distinguishes our construction from previous similar ones is that this in-between space is asymptotically narrower than $2^n$, forcing us to be more careful about the filling-in process.

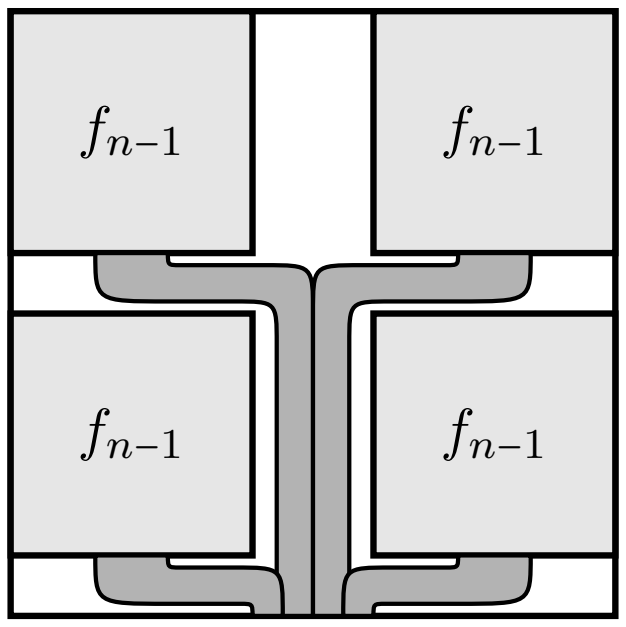
\begin{figure}
      \centering
      \begin{tikzpicture}[scale=0.4]
        \draw[very thick] (-5,-5) rectangle (5,5);
        \filldraw[very thick, fill=gray!20] (-5,1) rectangle (-1,5);
        \draw (-3,3) node {$f_{n-1}$};
        \filldraw[very thick, fill=gray!20] (1,1) rectangle (5,5);
        \draw (3,3) node {$f_{n-1}$};
        \filldraw[very thick, fill=gray!20] (-5,-4) rectangle (-1,0);
        \draw (-3,-2) node {$f_{n-1}$};
        \filldraw[very thick, fill=gray!20] (5,-4) rectangle (1,0);
        \draw (3,-2) node {$f_{n-1}$};
        \filldraw[thick, fill=gray!60]
            (-3.6,1) .. controls (-3.6,0.2) and (-3.6,0.2) .. (-2.4,0.2) -- (-1.3,0.2) .. controls (-.6,0.2) and (-.6,0.2) .. (-.6,-.5) -- (-.6,-5) -- (0,-5) -- (0,0) .. controls (0,.8) and (0,.8) .. (-.8,.8) -- (-2.2,.8) .. controls (-2.4,.8) and (-2.4,.8) .. (-2.4,1) -- cycle;
        \filldraw[thick, fill=gray!60]
            (3.6,1) .. controls (3.6,0.2) and (3.6,0.2) .. (2.4,0.2) -- (1.3,0.2) .. controls (.6,0.2) and (.6,0.2) .. (.6,-.5) -- (.6,-5) -- (0,-5) -- (0,0) .. controls (0,.8) and (0,.8) .. (.8,.8) -- (2.2,.8) .. controls (2.4,.8) and (2.4,.8) .. (2.4,1) -- cycle;
        \filldraw[thick, fill=gray!60]
            (-3.6,-4) .. controls (-3.6,-4.8) and (-3.6,-4.8) .. (-2.4,-4.8) -- (-1.2,-4.8) .. controls (-1,-4.8) and (-1,-4.8) .. (-1,-5) -- (-0.5,-5) .. controls (-0.5,-4.2) and (-0.5,-4.2) .. (-1.3,-4.2) -- (-2.2,-4.2) .. controls (-2.4,-4.2) and (-2.4,-4.2) .. (-2.4,-4) -- cycle;
        \filldraw[thick, fill=gray!60]
            (3.6,-4) .. controls (3.6,-4.8) and (3.6,-4.8) .. (2.4,-4.8) -- (1.2,-4.8) .. controls (1,-4.8) and (1,-4.8) .. (1,-5) -- (0.5,-5) .. controls (0.5,-4.2) and (0.5,-4.2) .. (1.3,-4.2) -- (2.2,-4.2) .. controls (2.4,-4.2) and (2.4,-4.2) .. (2.4,-4) -- cycle;
      \end{tikzpicture}
      \caption{A schematic picture of our inductive constructions.  The dark gray represents ``exhaust pipes'' which flush the ``errors'' in the copies of $f_{n-1}$ to the boundary of $Q_n$.}
      \label{fig:I-general}
\end{figure}

In both cases, the restriction of $f_{n-1}$ to the boundary of $Q_{n-1}$ contains a small ``error'' that prevents us from simply tiling Euclidean space with copies of $f_{n-1}$.  We then flow the errors from each copy of $f_{n-1}$ to the boundary of $Q_n$, combining them to make them more efficient.  See Figure \ref{fig:I-general} for a schematic illustration.

\subsection{Further discussion}
As mentioned above, the AI-generated papers \cite{hexagon1,hexagon2} show that quasi-isometric simply connected nilpotent Lie groups are isomorphic. In contrast, Theorem~\ref{main:emb} shows that there are ergodic maps and quasi-isometric embeddings that do not come from a Lie group homomorphism. It is natural to ask where the boundary between rigidity and flexibility lies. That is, when does a group $H$ admit ergodic maps or quasi-isometric embeddings $G\to H$ that do not correspond to a homomorphism?

A particular case that deserves further study is that of wrapping maps between nilpotent groups.  Previous results that restrict the behavior of quasi-isometries also apply to wrapping maps; as far as we know, those of \cite{hexagon2} do not.  Thus one could ask: if there is a wrapping map $G \to H$, are $G$ and $H$ isomorphic?  If not, what can be said about the relation ``$H$ admits a wrapping map from $G$''?  For example, is it symmetric, making it an equivalence relation?




One could also ask whether it is possible to get away with a simpler construction which does not use a dyadic decomposition or other ``multiscale'' methods.  That the answer is no is suggested by the Fourier-analytic methods of \cite[\S2]{BeGM}.  That paper analyzes maps $B^n(R) \to M$ by applying a Littlewood--Paley decomposition into dyadic frequency ranges to the pullbacks of forms generating the cohomology ring.  For example, a linear map to the torus gives constant forms; other simple wrapping maps give forms consisting of a constant term together with $O(1)$-periodic terms, the highest relevant frequency.  In contrast, one can show that a map whose induced homomorphism on cohomology does not preserve secondary operations cannot consist only of low-frequency terms and $O(1)$-periodic terms.  Instead, there must be terms in a positive proportion of frequency ranges, although their contributions may decrease exponentially with decreasing frequency.  This strongly suggests an inductive construction of the form in this paper.

\subsection*{Acknowledgements}
We thank David Fisher, Elia Portnoy, and Sasha Berdnikov for useful conversations.  The first author was supported by an NSERC Discovery Grant.  We would also like to thank the University of Fribourg and IMPAN for their hospitality during Summer 2026.  Our visit to IMPAN was partially supported by a Simons Foundation grant (award no.~SFI-MPS-T-Institutes-00010825) and Polish government funds as part of the Simons Semester in Geometric Analysis (funding agreement no.~MNiSW/2025/DAP/491).

\subsection*{AI declaration}
The authors used an LLM to search for some references and background and check the final draft for mathematical mistakes and typos.

\section{Ergodic maps and induced homomorphisms on cohomology}
Let $f:\RR^m \to M$ be a Lipschitz map.  We describe two ways to build algebra homomorphisms $H^*(M; \RR) \to \Lambda^*\RR^m$ and show that if $f$ is \emph{ergodic}, then these homomorphisms are well-defined and equal.

\subsection{Ergodic maps}
Let $G$ and $H$ be simply connected nilpotent Lie groups, and let $Y_0(G,H)$ be the space of maps $G \to H$ all of whose derivatives are bounded and which send $1_G \mapsto 1_H$.  (This technical condition may seem restrictive, but such a map can be obtained from any Lipschitz map by smoothing via convolution.) We equip $Y_0(G,H)$ with the $C^\infty$ topology.

The group $G$ acts on $Y_0(G,H)$ by
\[g \cdot f(x)=f(g)^{-1} \cdot f(g \cdot x).\]
Note that if $f \in Y_0(G,H)$, then the orbit $G\cdot f$ has compact closure by Arzelà--Ascoli.

Given $f \in Y_0(G,H)$, one can define a measure $\mu_n$ on $Y_0(G,H)$ as the average of translates of $f$ over a ball of radius $n$. That is, for a continuous compactly supported functional $A:Y_0(G,H) \to \RR$,
\begin{equation} \label{def:mu_n}
    \int Ad\mu_n=\fint_{B_n(G)} A(g \cdot f)dg.
\end{equation}
Then, following \cite{AY}, we say $f$ is \emph{ergodic} if the $\mu_n$ converge to a limit measure $\mu$ which is ergodic with respect to the action of $G$.

Theorem 1.1 of \cite{AY} states that an ergodic map induces a homomorphism $H^*(\mathfrak h;\RR) \to H^*(\mathfrak g;\RR)$ between the real cohomology rings of the groups, or rather their associated Lie algebras.  This homomorphism is given by averaging.  A cohomology class is represented by a left-invariant differential form $\omega$, and one defines
\begin{equation} \label{def:erg-hom}
    f^*_{\text{erg}}\omega=\lim_{n \to \infty} \fint_{B_n(G)} f^*\omega|_g dg,
\end{equation}
where the tangent spaces at different points are identified via the $G$-action.

Similarly, given a closed manifold $M$, one can define a space $Y(G,M)$ of maps $G \to M$ all of whose derivatives are bounded.  The group $G$ acts on $Y(G,M)$ by precomposition.  Once again, given a map $f \in Y(G,M)$, we can define a measure $\mu_n$ via \eqref{def:mu_n} and say that $f$ is ergodic if the $\mu_n$ converge to an ergodic measure $\mu$.  The theory in this context can be developed almost identically to the above, and in particular an ergodic map induces a homomorphism $f^*_{\text{erg}}:H^*(M;\RR) \to H^*(\mathfrak g;\RR)$ defined by \eqref{def:erg-hom}. If $f$ is an ergodic wrapping map, then $f^*_{\text{erg}}$ sends the fundamental class of $M$ to a nonzero element of $H^*(\mathfrak g;\RR)$, so it is injective by Poincaré duality.

\subsection{Flat forms and scaling limits}
Now we consider the case $G=\RR^m$.  Then one can define homomorphisms $H^*(\mathfrak h;\RR) \to \Lambda^*(\RR^m)$ (for a Lipschitz map $f:G \to H$) or $H^*(M;\RR) \to \Lambda^*(\RR^m)$ (for a Lipschitz map $f:G \to M$) via scaling limits.

We first briefly discuss flat differential forms, as studied by Whitney \cite[Ch.~IX]{Whi}.  These can be thought of as formal limits of smooth forms in the \emph{flat norm} given by
\[\lVert\omega\rVert_\flat=\lVert\omega\rVert_\infty+\lVert d\omega \rVert_\infty.\]
Flat forms have a number of relevant properties, for example the pullback of a smooth (or flat) form along a Lipschitz function is a flat form \cite[Theorem 3.6]{GKS}.  The flat forms are dual to flat currents, and we say that a sequence of flat forms \emph{weak-$^\flat$ converges} if its values on any flat current converge.  Following Whitney, we write $\Omega_\flat^*(M)$ for the complex of flat forms on $M$.

Let $\mathcal H=H^*(\mathfrak h;\RR)$, respectively $H^*(M;\RR)$.  Then we can write
\[\mathcal H=\RR[\omega_1,\ldots,\omega_r]/(d\beta_1,\ldots,d\beta_s),\]
where the $\omega_i$ and $\beta_j$ are fixed forms in $\Omega^*(H)^H$ (respectively, $\Omega^*(M)$).  Now let $\rho_t:\RR^m \to \RR^m$ be the map multiplying every vector by $t$, and consider forms
\[\omega_{i,n}=\frac{\rho_n^*f^*\omega_i}{n^{\deg(\omega_i)}}, \qquad \beta_{j,n}=\frac{\rho_n^*f^*\beta_j}{n^{\deg(\beta_j)+1}}.\]
Then $\lVert \omega_{n,i} \rVert_\infty$ is uniformly bounded, and $d\omega_{i,n}=0$.  Therefore, there is a subsequence $n_1,n_2,\ldots$ such that the $\omega_{i,n_k}$ weak-$\flat$ converge to $\omega_{i,\infty} \in \Omega^*_\flat(\RR^m)$.  Moreover, $\lVert \beta_{j,n} \rVert_\infty=O(n^{-1})$, and therefore the $\beta_{j,n_k}$ converges to $0$.  Since weak-$\flat$ limits preserve the differential (by definition) and wedge product (by \cite[\S IX.17]{Whi}), the homomorphism
\[\ph_\infty:\RR[x_1,\ldots,x_r] \to \Omega_\flat^*(\RR^m)\]
given by $\ph_\infty(\omega_i)=\omega_{i,\infty}$ factors through $\mathcal H$.  Finally, while flat forms are defined up to measure zero sets, one can still restrict $\ph_\infty$ to any of a full measure set of points $p$ to obtain a homomorphism $f^*_p:\mathcal H \to \Lambda^*\RR^m$.

Of course, this homomorphism is not uniquely defined in general, since we have made choices in defining the limit point as well as the point at which $\ph_n$ is to be evaluated.  However, for ergodic maps these choices lead to the same result:
\begin{prop} \label{prop:scal=erg}
    If $f:\RR^m \to H$ or $f:\RR^m \to M$ is an ergodic map, then $f^*_p$ does not depend on $p$ or a choice of subsequence for a full-measure subset of $\RR^m$ and is the same as $f^*_{\mathrm{erg}}$.
\end{prop}
We remark that this is a special case of \cite[Theorem 1.2]{Linden}.
\begin{proof}
    Without loss of generality, by rescaling, we can assume that $\lvert p \rvert<1$.  We will show that for every $p \in B_1(0)$ and every $0<\epsi<1-\lvert p \rvert$, the limit
    \[\lim_{n \to \infty} \fint_{B_\epsi(p)} \frac{\rho_n^*f^*\omega_i}{n^{\deg(\omega_i)}}=\lim_{n \to \infty} \fint_{B_{n\epsi}(np)} f^*\omega_i\]
    is well-defined and converges to $f^*_{\mathrm{erg}}(\omega_i)$.  If a sequence of smooth forms converges both in distribution and in the flat norm, then the limit is the same almost everywhere.  Therefore this suffices to show that $f^*_p=f^*_{\mathrm{erg}}$ for almost all $p$.

    We use notation for the case when the target is a group $H$, but the same argument applies in both cases.  Consider the sequence of measures $\nu_n$ on $Y_0(\RR^m,H)$ defined by
    \[\int Ad\nu_n=\epsi^m\fint_{B_{n\epsi}(np)} A(g \cdot f)dg,\]
    and let $\nu$ be an ultralimit of the $\nu_n$ with respect to any nonprincipal ultrafilter.  Then $\nu_n$ has total mass $\epsi^m$ and $\nu_n \leq \mu_n$, so we have that $\nu$ has total mass $\epsi^m$ and $\nu \leq \mu$.  Moreover, for any $g \in \RR^m$, $g \cdot \nu_n-\nu_n \to 0$ as $n \to \infty$, and therefore $\nu$ is invariant with respect to the action of $\RR^m$.  Since $\mu$ is ergodic with respect to this action, this means that $\nu=\epsi^m\mu$.

    Now in particular we can take a functional $A:Y_0(\RR^m,H) \to \Lambda^{\deg \omega_i}\RR^m$ given by $A(f)=f^*\omega_i|_0$.  It follows that using the same ultralimit $\varlimsup$,
    \[\varlimsup_{n \to \infty} \fint_{B_{n\epsi}(np)} f^*\omega_i=\epsi^{-m}\int Ad\nu=\int Ad\mu=\lim_{n \to \infty} \fint_{B_n(0)} f^*\omega_i=f^*_{\mathrm{erg}}(\omega_i).\]
    In particular, for any infinite subsequence, we can choose an ultrafilter which includes that subsequence.  Therefore this ultralimit is a genuine limit.
\end{proof}

\section{An exotic embedding between groups}

We now proceed with the proof of Theorem \ref{main:emb}, restated here:
\begin{repthm}{main:emb}
    There is an ergodic Lipschitz map
    \[\RR^2 \to \HH \times_Z J^2(\RR^2)\]
    whose induced map on cohomology is surjective and does not preserve secondary cohomology operations.
\end{repthm}

\subsection{Algebraic setup}
Rather than giving the full definition of the jet space Carnot groups, we explicitly write down the Lie algebra of $J^2(\RR^2)$.  It is spanned by elements
\[X_1,X_2,U_{\emptyset},U_1,U_2,U_{11},U_{12},U_{22},\]
and the only nontrivial Lie brackets are of the form
\[[X_i,U_I]=U_{I \setminus \{i\}},\]
where $I$ is a multiset containing $i$.  Thus for example $[X_1,U_{11}]=U_1$.  The center is generated by $U_\emptyset$.

Let $Y_1,Y_2$ be the horizontal generators of $\HH$.  Recall that the Chevalley--Eilenberg complex of invariant differential forms on a Lie group is generated by the dual of the Lie algebra, with a differential dual to the Lie bracket.  Writing dual generators using lowercase letters, we get that the differential of the invariant forms of $\HH \times_Z J^2(\RR^2)$ is given by
\begin{align*}
    dy_1 &= dy_2=dx_1=dx_2=du_{11}=du_{12}=du_{22}=0 \\
    du_1 &= x_1u_{11}+x_2u_{12} \\
    du_2 &= x_1u_{12}+x_2u_{22} \\
    du_\emptyset &= y_1y_2+x_1u_1+x_2u_2.
\end{align*}

Define a secondary rational cohomology operation $M$ as follows.  Given $a,b,c,d,e \in H^1(X)$ such that $ac+bd=0$ and $ad+be=0$, let
\[M(a,b,c,d,e)=\{f \in H^2(X) : f=[\alpha \wedge \Prim(\alpha \wedge \gamma+\beta \wedge \delta)+\beta \wedge \Prim(\alpha \wedge \delta+\beta \wedge \epsi)]\},\]
where $\alpha,\beta,\gamma,\delta,\epsi$ are forms representing $a,b,c,d,e$ and $\Prim(\omega)$ is a primitive of $\omega$. The operation is ambiguous in general.  However, the set $M(x_1,x_2,u_{11},u_{12},u_{22}) \subseteq H^2(\HH \times_Z J^2(\RR^2))$ contains the class
\[[x_1u_1+x_2u_2]=-[y_1y_2].\]
Thus to prove the theorem it is enough to construct a map whose induced homomorphism on cohomology sends $x_1,x_2,u_{11},u_{12},u_{22} \mapsto 0$ but $y_1 \mapsto dt_1$, $y_2 \mapsto dt_2$, where $t_1$ and $t_2$ are the coordinates on $\RR^2$.

The proof uses two main facts.  First, for every $r$, the word
\[[\exp(rY_1),\exp(rY_2)][\exp(r^{2/3}X_1),[\exp(r^{2/3}X_1),\exp(r^{2/3}U_{11})]]^{-1}\]
denotes the identity element in $\HH \times_Z J^2(\RR^2)$.  Secondly, if one considers this word as representing a piecewise geodesic curve, the length of the curve for large $r$ is mostly in the first commutator.  Thus in some sense $[\exp(rY_1),\exp(rY_2)]$ is ``almost trivial''.

\subsection{Inductive construction}
By induction on $n$, we will construct a $C$-Lipschitz map $f_n:[-R_n,R_n]^2 \to \HH \times_Z J^2(\RR^2)$, where $C$ (independent of $n$) will be determined later and $R_n$ is given inductively by
\begin{equation} \label{eqn:R_N}
    R_0=1, \qquad S_n=2^{2n/3}, \qquad R_n=2R_{n-1}+S_n.
\end{equation}
Notice that
\begin{equation} \label{eqn:R_N-sum}
    R_n=2^{2n/3}+2 \cdot 2^{2(n-1)/3}+ \cdots +2^{n-1} \cdot 2^{2/3}+2^n \leq 2^n \sum_{k=0}^\infty 2^{-k/3}=\frac{2^n}{1-2^{-1/3}}.
\end{equation}

We start by defining the image of $f_n$ on the edges of $[-R_n,R_n]^2$. Each edge will be parameterized with variable, but uniformly bounded speed, to be specified later. The right and left sides travel along geodesics in the $Y_2$ direction for a distance of $2^n$. In fact, the right and left sides will be translations of each other. The top side travels along a geodesic in the $Y_1$ direction at bounded but not constant speed, and the bottom side travels along a piecewise geodesic curve corresponding to the word
\[\beta_n = \exp(2^{n-1}Y_1)\lambda_n\exp(2^{n-1}Y_1),\]
where
\[\lambda_n = [\exp(2^{2n/3}X_1),[\exp(2^{2n/3}X_1),\exp(2^{2n/3}U_{11})]].\]





The concatenation of these four paths is a loop that we denote by $\gamma_n$. We now explain how to construct the map $f_n$. For $n=0$, we define $f_0$ so that each edge traces one of the paths above with constant speed and choose a Lipschitz filling $f_0:[-1,1]^2 \to \HH \times_Z J^2(\RR^2)$ for the loop $\gamma_0$.

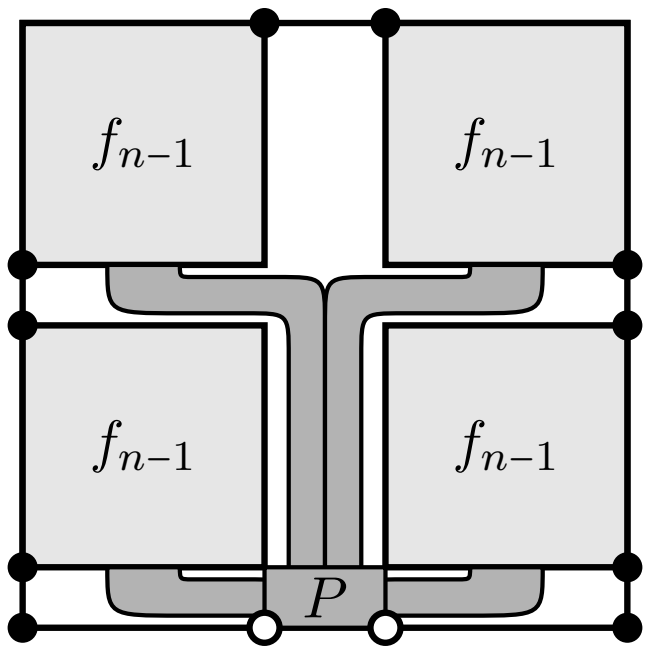
\begin{figure}
      \centering
      \begin{tikzpicture}[scale=0.4]
        \draw[very thick] (-5,-5) rectangle (5,5);
        \filldraw[very thick, fill=gray!20] (-5,1) rectangle (-1,5);
        \draw (-3,3) node {$f_{n-1}$};
        \filldraw[very thick, fill=gray!20] (1,1) rectangle (5,5);
        \draw (3,3) node {$f_{n-1}$};
        \filldraw[very thick, fill=gray!20] (-5,-4) rectangle (-1,0);
        \draw (-3,-2) node {$f_{n-1}$};
        \filldraw[very thick, fill=gray!20] (5,-4) rectangle (1,0);
        \draw (3,-2) node {$f_{n-1}$};
        \filldraw[thick, fill=gray!60]
            (-3.6,1) .. controls (-3.6,0.2) and (-3.6,0.2) .. (-2.4,0.2) -- (-1.3,0.2) .. controls (-.6,0.2) and (-.6,0.2) .. (-.6,-.5) -- (-.6,-5) -- (0,-5) -- (0,0) .. controls (0,.8) and (0,.8) .. (-.8,.8) -- (-2.2,.8) .. controls (-2.4,.8) and (-2.4,.8) .. (-2.4,1) -- cycle;
        \filldraw[thick, fill=gray!60]
            (3.6,1) .. controls (3.6,0.2) and (3.6,0.2) .. (2.4,0.2) -- (1.3,0.2) .. controls (.6,0.2) and (.6,0.2) .. (.6,-.5) -- (.6,-5) -- (0,-5) -- (0,0) .. controls (0,.8) and (0,.8) .. (.8,.8) -- (2.2,.8) .. controls (2.4,.8) and (2.4,.8) .. (2.4,1) -- cycle;
        \filldraw[thick, fill=gray!60]
            (-3.6,-4) .. controls (-3.6,-4.8) and (-3.6,-4.8) .. (-2.4,-4.8) -- (-1.2,-4.8) .. controls (-1,-4.8) and (-1,-4.8) .. (-1,-5) -- (-0.5,-5) .. controls (-0.5,-4.2) and (-0.5,-4.2) .. (-1.3,-4.2) -- (-2.2,-4.2) .. controls (-2.4,-4.2) and (-2.4,-4.2) .. (-2.4,-4) -- cycle;
        \filldraw[thick, fill=gray!60]
            (3.6,-4) .. controls (3.6,-4.8) and (3.6,-4.8) .. (2.4,-4.8) -- (1.2,-4.8) .. controls (1,-4.8) and (1,-4.8) .. (1,-5) -- (0.5,-5) .. controls (0.5,-4.2) and (0.5,-4.2) .. (1.3,-4.2) -- (2.2,-4.2) .. controls (2.4,-4.2) and (2.4,-4.2) .. (2.4,-4) -- cycle;
        \filldraw[thick, fill=gray!60] (-1,-5) rectangle (1,-4);
        \draw (0,-4.5) node {$P$};
        \tikzstyle{vertex}=[circle, fill, inner sep=2pt]
        \foreach \point in {(-5,0), (-5,1), (-1,5), (1,5), (5,0), (5,1), (-5,-5), (-5,-4), (5,-5), (5,-4)}
            \node [vertex] at \point {};
        \tikzstyle{openvertex}=[circle, draw, fill=white, very thick, inner sep=2pt]
        \foreach \point in {(-1,-5), (1,-5)}
           \node [openvertex] at \point {};
      \end{tikzpicture}
      \caption{The set $\mathtt I$ is in white and dark gray.  The dark gray set consists of the four tubes and the rectangle $P$.}
      \label{fig:I-thmA}
\end{figure}

When $n \geq 1$, $f_n$ will consist of four translates of $f_{n-1}$ plus some padding, arranged as in Figure~\ref{fig:I-thmA}. The four squares in the figure have coordinates
\begin{align*}
  [-R_n,-S_n] &\times [S_n,R_n] & [S_n,R_n] &\times [S_n,R_n] \\
  [-R_n,-S_n] &\times [-R_n+S_n,0] & [S_n,R_n] &\times [-R_n+S_n,0].
\end{align*}
On each square, we set $f_n$ to be $f_{n-1}$ pre- and postcomposed by a translation.
The figure has five pairs of black dots, two each on the left and right and one on top, and we choose the translations so that for each pair, $f_n$ maps both dots to a single point. This determines the translations up to a global translation; we will choose the global translation so that $f_n(0,0)$ is the identity.

Next, we describe $f_n$ on $\partial [-R_n,R_n]^2$. The map is already defined on the intersections between $\partial [-R_n,R_n]^2$ and the translates of $f_{n-1}$. We define $f_n$ to be constant on the segment between each pair of black dots. The bottom edge is divided into three segments: $[-R_n, -S_n]$, $[-S_n,S_n]$, and $[S_n,R_n]$. We can divide the top edge into segments in the same way. Then $f_n$ sends the left and right segments of the top edge to parameterizations of geodesics in the $Y_2$ direction and it is constant on the middle segment. We define $f_n$ on the bottom edge so that the left and right segments are translates of the left and right segments of the top edge, and the middle segment parameterizes the curve corresponding to $\lambda_n$ with constant speed. 

It remains to define $f_n$ on the remaining area of the square, which we refer to as $\mathtt I$. We will define a map $\tilde{f}_n: \tI \to \HH \times J^2(\RR^2)$ and define $f_n|_{\tI}$ to be the quotient of $\tilde{f}_n$.
The key observation is that if we start at the lower left and go counterclockwise, then $f_n|_{\partial \tI}$ parameterizes the closed curve corresponding to
\[\beta_n \beta_{n-1}^{-1} Y_1^{2^{n-1}} Y_2^{2^{n-1}} \beta_{n-1}^{-1} Y_1^{2^{n-1}} Y_1^{-2^{n-1}} \beta_{n-1}^{-1}Y_2^{2^{n-1}}Y_1^{-2^{n-1}}\beta_{n-1}^{-1}.\]
This word represents the identity in $\HH \times J^2(\RR^2)$, not just in $\HH \times_Z J^2(\RR^2)$, so we define $\tilde{f}_n|_{\partial \tI}$ to be the corresponding closed curve in $\HH \times J^2(\RR^2)$. This lets us extend $\tilde{f}_n = (f_H, f_J)$ to the rest of $\tI$ one coordinate at a time.



We have constructed $\tilde{f}_n$ so that the values of $f_H$ on opposite sides of $\tI$ match up, so we can define $f_H$ by setting it to be independent of $t_2$ on the set $[-R_n,R_n] \times ([-R_n,-R_n+S_n] \cup [0,S_n])$ and independent of $t_1$ on $[-S_n,S_n] \times [-R_n,R_n]$.

Fixing the map $f_J:\mathtt I \to J^2(\RR^2)$ requires slightly more effort.  On $\partial \tI$, $f_J$ is nonconstant only on $\{-R_n\} \times [-S_n,S_n]$ and the four corresponding intervals on the bottom of each copy of $f_{n-1}$.  We specify the map separately on the rectangle $P=[-S_n,S_n] \times [-R_n,-R_n+S_n]$ and on tubes of thickness $\sim S_n$ connecting the four intervals to the boundary of this rectangle, as pictured in Figure \ref{fig:I-thmA}.  Outside these regions, the map will be locally constant.  Considering the tubes as $C$-bilipschitz images of a rectangle, we extend $f_J$ to them by having it depend only on the cross-sectional coordinate; since it is already fixed on one side, this is well-defined.  Now we have defined $f_J$ outside the interior of the rectangle $P$.  On this rectangle, we use the Lipschitz $1$-connectedness of $J^2(\RR^2)$, see \cite{WY<n}, to fix a filling whose Lipschitz constant is a constant multiple of that of the map on the boundary. Since $f_H$ and $f_J$ are both Lipschitz with a constant independent of $n$, so are $\tilde{f}_n$ and $f_n$.

\subsection{Construction of $f$ as a limit}
So far we have constructed maps $f_n:[-R_n,R_n]^2 \to \HH \times_Z J^2(\RR^2)$ such that each $f_n$ contains four translates of $f_{n-1}$, one in each of the four quadrants.  Let
\[f_n^{(a,b)}:[-R_n+a,R_n+a] \times [-R_n+b,R_n+b] \to \HH \times_Z J^2(\RR^2)\]
be the translate of $f_n$ by $(a,b)$.  By alternating expanding to the northeast and to the southwest, we get a sequence of $(a_n,b_n)$ such that every $f_n^{(a_n,b_n)}$ extends $f_{n-1}^{(a_{n-1},b_{n-1})}$ and $\lvert a_n \rvert,\lvert b_n \rvert<R_n/2$.  Then the limit of this sequence is a $C$-Lipschitz map $f:\RR^2 \to \HH \times_Z J^2(\RR^2)$.  It remains to show that this map is ergodic (after smoothing) and to compute the induced homomorphism on cohomology rings.

\subsection{Ergodicity of $f$}\label{sec:ergodic}

For $r>0$, let $D(r) = [-r,r]^2$. For $n\ge 0$, let $D_n = [-R_n,R_n]^2$. Let $\hat{f}:\RR^2\to G$ denote the mollification of $f$ by a smooth kernel supported in the unit ball.  Finally, define $T_v:\RR^2 \to \RR^2$ to be translation by the vector $v \in \RR^2$.

While $f$ is not periodic, it contains many copies of the $f_k$'s, with density going to $1$ as $k\to\infty$. We formalize this in the following definition.


\begin{defn}\label{def:almost-periodic}
  For $g:\R^2 \to G$, $L>0$, and $h : D(L) \to G$, an \emph{$h$-square} for $g$ is a square $T_vD(L)$ such that $T_vg|_{D(L)} = h$. For any bounded measurable subset $U\subset \RR^2$, let $a_h(g,U)$ be the total area of the largest collection of disjoint $h$-squares for $g$ that is contained in $U$. Let $\rho_h(g,U) = |U|^{-1} a_h(g,U)$ and define the \emph{$h$-density} of $g$ by
  \[\rho_h(g) := \liminf_{r\to \infty} \rho_h(g,B_r).\]
  Let $h_i:D(L_i)\to G$ be a sequence of functions such that $L_i\to \infty$.
  We say that $g$ is \emph{quasiperiodic} with respect to $(h_i)_i$ if 
  \[\lim_{i\to \infty} \rho_{h_i}(g) =1.\]
\end{defn}

We will show that $f$ and $\hat{f}$ are quasiperiodic, use quasiperiodicity to compute $\mu$ in terms of the $f_k$, and finally prove that $\mu$ is ergodic. The proof relies on the following estimate.

\begin{lemma}\label{lem:density-estimate}
  There is a $c>0$ with the following property. Suppose that $n\ge 0$, $2^{\frac{5}{6}n}\le r \le 2^n$. For any $v\in D(R_n - r)$ and $k\le \frac{3}{4}n - 1$, there is a subset $E\subset B_r(v)$ consisting of disjoint $f_k$-squares for $f_n$ such that
  \begin{equation}\label{eq:density-estimate}
    |E| \ge |B_r|\left(1 - c \cdot 2^{-\frac{k}{3}} - c \cdot 2^{-\frac{n}{12}}\right).
  \end{equation}
\end{lemma}

The exponent $\frac{k}{3}$ in \eqref{eq:density-estimate} comes from the following bound.  By \eqref{eqn:R_N-sum},
\[R_n = \sum_{k=0}^n 2^{n-k} \cdot 2^{2k/3} \leq \frac{2^n}{1-2^{-1/3}}.\]
Let $C=\frac{1}{1-2^{-1/3}} \approx 4.85$.
Then
\begin{equation}\label{eq:Rn-est}
  (C - 5\cdot  2^{-\frac{n}{3}})2^n \le 2^n\left(C - \sum_{k=n+1}^{\infty} 2^{-\frac{k}{3}}\right) = R_n \le C \cdot 2^n.
\end{equation}

\begin{proof}[Proof of Lemma~\ref{lem:density-estimate}]
  Let $k_0 = \lfloor \frac{3}{4}n\rfloor$. By construction, $f_{n}$ has $4^{n-k_0}$ disjoint $f_{k_0}$-squares arranged in an irregular grid. Let
  $V\subset D(R_n)$ be the set of centers of these squares. The spacing of the grid varies, but adjacent rows and columns are separated by a gap of width at most
  \begin{equation}\label{eq:A-est}
    A = \sum_{j=k_0+1}^n S_j \le 5\cdot 2^{\frac{2}{3}n}.
  \end{equation}
  Therefore, 
  \begin{equation}\label{eq:square-cover}
    D(R_n)\subset \bigcup_{v\in V} T_v D(R_{k_0} + A).
  \end{equation}


  Suppose that $2^{\frac{5}{6}n}\le r \le 2^n$ and let $p\in D(R_n - r)$. Let $r' = r - 2\sqrt{2}(R_{k_0}+A)$. By \eqref{eq:square-cover}, $B_{r'}(p)$ is covered by squares of the form $T_v D(R_{k_0} + A)$ for $v\in V$. This takes at least
  \[N = \frac{|B_{r'}(p)|}{4 (R_{k_0} + A)^2}\]
  such squares. If $T_v D(R_{k_0} + A)$ intersects $B_{r'}(p)$, then $T_v D(R_{k_0})$ is an $f_{k_0}$-square contained in $B_r(p)$. Therefore, $B_r(p)$ contains at least $N$ disjoint $f_{k_0}$-squares. Let $k\le k_0$. Each $f_{k_0}$-square contains $4^{k_0-k}$ disjoint $f_k$-squares, so $B_r(p)$ contains $4^{k_0-k} N$ disjoint $f_k$-squares.

  The fraction of $B_r(p)$ outside these squares is
  \begin{align*}
  u &\le 1 - \frac{4^{k_0-k} (2R_{k})^2 N}{|B_r(p)|} = 1 - \frac{|B_{r'}|}{|B_r|} \cdot \frac{4^{k_0-k} R_{k}^2}{R_{k_0}^2} \cdot \frac{R_{k_0}^2}{(R_{k_0} + A)^2} \\
  & \le \left(1- \frac{|B_{r'}|}{|B_r|}\right) + \left(1 - \frac{4^{k_0-k} R_{k}^2}{R_{k_0}^2}\right) + \left(1 - \frac{R_{k_0}^2}{(R_{k_0} + A)^2}\right)\\
  & \lesssim \frac{r-r'}{r} + \frac{2^{-\frac{k}{3}}}{C} + \frac{A}{R_{k_0}},
  \end{align*}
  where $C$ is as in \eqref{eq:Rn-est}.
  By the choice of $r'$ and \eqref{eq:A-est},
  \[u \lesssim \frac{R_{k_0} + A}{r} + 2^{-\frac{k}{3}} + \frac{A}{R_{k_0}} \lesssim 2^{-\frac{5}{6}n} 2^{\frac{3}{4}n} + 2^{-\frac{k}{3}} + 2^{\frac{2}{3}n} 2^{-\frac{3}{4}n} \lesssim 2^{-\frac{n}{12}} + 2^{-\frac{k}{3}},\]
  as desired.
\end{proof}


We first use this estimate to show that $f$ and $\hat{f}$ are quasiperiodic.
\begin{lemma}\label{lem:quasiperiodic}
  The function $f$ is quasiperiodic with respect to the $f_k$. Furthermore, for $k\ge 0$, let $\hat{f}_k : \RR^2 \to G$ denote the mollification of $f_k$ by the kernel used to mollify $f$, where we extend $f_k$ by $0$ outside $D_k$, and let $\hat{D}_k= D(R_k-1)$. Then $\hat{f}$ is quasiperiodic with respect to the restrictions $\hat{f}_k|_{\hat{D}_k}$.
\end{lemma}

\begin{proof}
  By construction, there is a sequence of squares $Q_n\subset \RR^2$, centered at $v_n$ and containing $0$, such that $Q_n$ is an $f_n$-square for $f$. In fact, one can show inductively that $v_n \in D(\frac{1}{2}R_n)$ for all $n$.

  Let $n_0$ be large enough that $2^{\frac{5}{6}(n_0+1)} \le 2^{n_0}\le \frac{1}{2}R_{n_0}$ and $k\le \frac{3}{4}n_0 - 1$. Let $r_0 = 2^{\frac{5}{6}n_0}$. If $r\ge r_0$, then there is an $n\ge n_0$ such that $2^{\frac{5}{6}n}\le r \le 2^n$.

  By Lemma~\ref{lem:density-estimate}, there is a subset $E\subset B_r$ consisting of disjoint $f_k$-squares for $f$ that satisfies \eqref{eq:density-estimate}. That is, $f$ is quasiperiodic with respect to the $f_k$'s. If $T_vD(R_k)$ is an $f_k$-square for $f$, then $T_vD(R_k-1)$ is a $\hat{f}_k|_{\hat{D}_k}$-square for $\hat{f}$, so
  \[\rho_{\hat{f}_k|_{\hat{D}_k}}(\hat{f}) \ge \frac{|D(R_k-1)|}{|D(R_k)|} \rho_{f_k}(f),\]
  which goes to $1$ as $k\to \infty$.
\end{proof}

Next, we show that quasiperiodic functions all have the same empirical measure.
For $R>0$, we say that a continuous function $A: Y_0 \to \RR$ has \emph{$R$-bounded dependence} if $A(g)$ depends only on $g|_{B_R}$.

\begin{lemma}\label{lem:mu-squares}
  Let $A: Y_0 \to \RR$ be a bounded measurable function with $R$-bounded dependence. If $g\in Y_0$ is quasiperiodic with respect to the $\hat{f}_k|_{\hat{D}_k}$, then
  \begin{equation}\label{eq:avg-squares}
    \lim_{r\to \infty} \fint_{B_r} A(T_vg) \ud v = \lim_{k\to \infty} \fint_{D_k} A(T_x\hat{f}_k) \ud x.
  \end{equation}
  In particular, by taking $g = \hat{f}$, when $A$ is continuous we obtain
  \begin{equation}\label{eq:mu-squares}
    \int_{Y_0} A \ud \mu = \lim_{k\to \infty} \fint_{D_k} A(T_x\hat{f}_k) \ud x.
  \end{equation}
\end{lemma}
\begin{proof}
  We first show that the right-hand limit in \eqref{eq:avg-squares} exists. For $k\ge 0$, let
  \[I_k = |D_k|^{-1} \int_{D(R_k - R - 1)} A(T_x\hat{f}_k)\ud x=\fint_{D_k} A(T_x\hat{f}_k) \ud x \pm O(R/R_k).\]
  Note that $f_{k+1}$ contains four translates of $f_k$. Let   $w_1,w_2,w_3,w_4\in \RR^2$ be the vectors such that $T_{w_i} f_{k+1}$ agrees with $f_k$ on $D_k$ and let $K = \bigcup_{i=1}^4 T_{w_i} D(R_k - R - 1)$. Then  
  \[\int_{K} A(T_x\hat{f}_{k+1})\ud x = 4 |D_k| I_k\]
  and
  \[I_{k+1} = \frac{4 |D_k| I_k}{|D_{k+1}|} + |D_{k+1}|^{-1}\int_{D(R_{k+1}-R-1)\setminus K} A(T_x\hat{f}_{k+1})\ud x.\]
  Let $M = \|A\|_\infty$. Then $|I_k|\le M$ and 
  \[|I_k - I_{k+1}| \le |I_k|\left(1 - \frac{4 |D_k|}{|D_{k+1}|}\right) + \frac{M|D(R_{k+1})\setminus K|}{|D_{k+1}|} \lesssim 
    \frac{S_{k+1}}{R_{k+1}} |I_k| + M \frac{R+1+S_k}{R_{k+1}}
    \lesssim_{R} 2^{-\frac{k}{3}}M
  \]
  when $k$ is sufficiently large. Therefore, $(I_k)_k$ is a Cauchy sequence, and we can set
  \[L = \lim_{k\to \infty} I_k=\lim_{k\to \infty} \fint_{D_k} A(T_x\hat{f}_k) \ud x.\]

  Now we prove the equality \eqref{eq:avg-squares}. 
  Let $\epsilon > 0$ and let $k>0$ be large enough that
  \[(R_k - R - 1)^2 \ge (1-\epsilon) R_k^2\]
  and $|L-I_k| < \epsilon$. 
  If $r$ is sufficiently large, then there is a subset $E \subset B_r$ consisting of disjoint $\hat{f}_k|_{\hat{D}_k}$-squares for $g$ such that $|E| \ge (1-\epsilon) |B_r|$. We write $E = \bigcup_{i=1}^N T_{x_i} \hat D_k$ for some $x_1,\dots, x_N$ and let $E(b) = \bigcup_{i=1}^N T_{x_i} D(R_k-1+b)$. By our choice of $k$,
  \begin{equation}\label{eq:eprime}
    |E(-R)| \ge (1-\epsilon) |E| \ge (1-2\epsilon)|B_r|.
  \end{equation}

  If $v\in T_{x_i} D(R_k-R-1)$, then
  \[(T_vg)|_{B_R} = (T_{v-x_i} T_{x_i} g)|_{B_R} = (T_{v-x_i} \hat{f}_k)|_{B_R},\]
  so, substituting $w=v-x_i$, for each $i \leq N$ we have
  \[\int_{T_{x_i} D(R_k-R-1)} A(T_vg) \ud v = \int_{D(R_k-R-1)} A(T_w \hat{f}_k) \ud w = |D_k| I_k.\]
  Let $J_r = \fint_{B_r} A(T_vg) \ud v$. Then 
  \[J_r = \frac{N \lvert D_k \rvert}{|B_r|} I_k + |B_r|^{-1} \int_{B_r\setminus E(-R)} A(T_vg)\ud v.\]
  Now
  \[\lvert E \rvert \leq N \lvert D_k \rvert=\left(\frac{R_k}{R_k-1}\right)^2\lvert E \rvert \leq (1+\epsi)\lvert E \rvert.\]
  By \eqref{eq:eprime},
  \[|I_k - J_r| \le \left\lvert 1-\frac{N \lvert D_k \rvert}{|B_r|}\right\rvert |I_k| + \frac{|B_r\setminus E'|}{|B_r|} M \le 3 \epsilon M,\]
  and thus $|L-J_r| \le |L-I_k| + 3\epsilon M \le (3M+1)\epsilon$. Therefore, $\lim_{r\to \infty} J_r = L$, as desired.
\end{proof}

We can generalize the lemma above to arbitrary continuous functions as follows.
\begin{lemma}
  For any continuous $A: Y_0\to \RR$ and any $\epsilon>0$, there is a function $\hat{A}$ with bounded dependence such that $\|\hat{A} - A\|_{L_\infty(\mu)} < \epsilon$. Therefore, the functions with bounded dependence are dense in $L_1(\mu)$.
\end{lemma}
\begin{proof}
  For $r>1$, let $p_r: \R^2\to \R^2$ be a smooth map such that $p_r(x) = x$ when $|x|\le r$ and $p_r(x) = r\frac{x}{|x|}$ when $|x|\ge 2r$; we can choose $p_r$ so that the partial derivatives of $p_r$ are bounded by a constant independent of $r$ and so that it is supported in $B_{2r}$. 
  
  Since $f$ is Lipschitz, there is a sequence $\mathbf{c} = (c_k)_k$ such that the $k$th-order partial derivatives of $\hat{f}$ are bounded by $c_k$. Let $Z_{\mathbf{c}}$ be the compact subset of $Y_0$ consisting of functions with $k$th-order partials bounded by $c_k$. Then there is a $\mathbf{c}'$ such that if $g\in Z_{\mathbf{c}}$, then $g\circ p_r \in Z_{\mathbf{c}'}$ for all $r>1$.
  
  Recall that $Y_0$ is equipped with the Fréchet metric corresponding to seminorms of the form $\|\partial^{(a,b)}g\|_{L_\infty(B_r)}$, where $a,b$, and $r$ range over the nonnegative integers. Then for any $\epsilon > 0$, there is an $r>1$ such that $d(g, g\circ p_r) < \epsilon$ for all $g\in Z_{\mathbf{c}}$. Let $\hat{A}_r(g) = A(g\circ p_r)$. Then $\hat{A}_r$ has $2r$-bounded dependence. Since $Z_{\mathbf{c}'}$ is compact, $A$ is uniformly continuous on $Z_{\mathbf{c}'}$, so $\hat{A}_r$ converges uniformly to $A$ on $\supp \mu \subset Z_{\mathbf{c}'}$. Therefore, functions with bounded dependence are dense in the set of continuous functions and thus in $L_1(\mu)$.
\end{proof}

Finally, we prove the ergodicity of $\mu$.
\begin{prop}
  The limit measure $\mu$ is ergodic with respect to the action of $\RR^2$ on $Y_0$.
\end{prop}
\begin{proof}
  Let $A\in C(Y_0,\RR)$ be a function with bounded dependence and let $T_vA(g) = A(T_v g)$ denote the action of $\RR^2$ on $C(Y_0,\RR)$. We claim that 
  \begin{equation}\label{eq:time-space}
    \lim_{R \to \infty} \fint_{B_R} T_v A(g) \ud v = \lim_{R \to \infty} \fint_{B_R} A(T_v g)\ud v = \int A \ud \mu \qquad \text{for $\mu$-a.e.\ }g\in Y_0.
  \end{equation}
  That is, as $R \to \infty$, $\fint_{B_R} T_v A \ud v$ converges in $L_1(\mu)$ to a constant function. Since the functions with bounded dependence are dense in $L_1(\mu)$, this will imply that $\fint_{B_R} T_v A \ud v$ converges in $L_1(\mu)$ to a constant function for any $A\in L_1(\mu)$. In particular, any $\RR^2$-invariant function is $\mu$-a.e.\ constant, so $\mu$ is ergodic.

  It remains to demonstrate \eqref{eq:time-space}.  By Lemma \ref{lem:mu-squares}, it suffices to show that $\mu$-almost every $g \in Y_0$ is $(\hat f_k|_{\hat D_k})$-quasiperiodic.  For $k\ge 0$ and $r>0$, let $M_k = 2^{\frac{11}{12}k}$, let $\hat{f}_k:\RR^2\to G$ be as in Lemma~\ref{lem:mu-squares}, and let $\hat{D}_k= D(R_k-1)$. Let 
  \[W_k = \{g \in Y_0 : \exists v\in D(R_k - M_k) \text{ such that } (T_v g)|_{\hat{D}_k} = \hat{f}_k |_{\hat{D}_k}\}.\]
  We claim that $1-\mu(W_k) \lesssim 2^{-\frac{k}{12}}$.

  Let $n>k$. If $T_vD_k$ is an $f_k$-square for $f_n$, then $T_{v + x}\hat{f}_n \in W_k$ for all $x\in D(R_k-M_k)$. Since $D_n$ contains $4^{n-k}$ disjoint $f_k$-squares, 
  \[\int_{D_n} \one_{W_k}(T_x\hat{f}_n) \ud x \ge 4^{n-k} \cdot 4(R_k-M_k)^2 = 4(2^{n-k} R_k-2^{n-k} M_k)^2.\]
  By \eqref{eq:Rn-est}, 
  \[2^{n-k} R_k-2^{n-k} M_k \ge (C - 5 \cdot 2^{-\frac{k}{3}}) 2^n - 2^{n - \frac{k}{12}} \ge R_n - 5 \cdot 2^{n-\frac{k}{3}} - 2^{n - \frac{k}{12}} \ge R_n - 2\cdot 2^{n - \frac{k}{12}}\]
  when $k$ is large. Therefore,  
  \begin{equation} \label{eqn:1(W_k)}
    |D_n| - \int_{D_n} \one_{W_k}(T_x\hat{f}_n) \le 4R_n^2 - 4(R_n- 2\cdot 2^{n - \frac{k}{12}})^2  \lesssim R_n \cdot 2^{n-\frac{k}{12}}\approx 2^{-\frac{k}{12}}|D_n|.
  \end{equation}
  Since $W_k$ is closed,
  \[\mu(W_k) \geq \limsup_{r \to \infty} \fint_{B_r} \one_{W_k}(T_x\hat{f}_n)\ud x.\]
  Therefore, by \eqref{eqn:1(W_k)} and Lemma~\ref{lem:mu-squares}, 
  \[\mu(Y_0\setminus W_k) \leq 1 - \lim_{n\to \infty} \fint_{D_n} \one_{W_k}(T_x\hat{f}_n)\ud x \lesssim 2^{-\frac{k}{12}}.\]

  Since $\sum_{n=0}^\infty \mu(Y_0\setminus W_n) < \infty$, the Borel--Cantelli lemma implies that for $\mu$-a.e.\ $g\in Y_0$, there are only finitely many $n$ such that $g\in Y_0\setminus W_n$. Suppose that $g\in Y_0$ and $N>50$ is such that $g\in W_n$ for all $n\ge N$. We claim that $g$ is quasiperiodic with respect to the $\hat{f}_k |_{\hat{D}_k}$'s.

  Let $k \ge N$ and let $r > 2^{2k}$. Let $n$ be an integer such that $2^{\frac{5}{6}n}\le r \le 2^{\frac{5}{6}(n+1)}$; then $r \le M_n - 1$ and $n \ge 2k$. Since $g\in W_n$, there is a $v\in D(R_n - M_n)$ such that $(T_v g)|_{\hat{D}_n} = \hat{f}_n |_{\hat{D}_n}$. By Lemma~\ref{lem:density-estimate}, there is an $E\subset B_r(-v)$ consisting of disjoint $f_k$-squares for $f_n$ that satisfies \eqref{eq:density-estimate}, i.e.,
  \[\frac{|E|}{|B_r|} \ge 1 - c 2^{-\frac{k}{3}} - c 2^{-\frac{n}{12}} \ge 1 - 2 c 2^{-\frac{k}{6}}.\]
  Each of these $f_k$-squares has area $|D(R_k)|$ and corresponds to a $\hat{f}_k |_{\hat{D}_k}$-square for $g$ of area $|D(R_k-1)|$. Therefore, if $E'\subset B_r$ is the set of such squares, then
  \[\rho_{\hat{f}_k |_{\hat{D}_k}}(g,B_r) \ge \frac{|E'|}{|B_r|} = \frac{|D(R_k-1)|}{|D(R_k)|}\frac{|E|}{|B_r|}\ge \frac{|D(R_k-1)|}{|D(R_k)|}(1-2c2^{-\frac{k}{6}})\]
  for any $r > 2^{2k}$. Let $\rho_k$ denote the right side of this inequality. Then $\rho_{\hat{f}_k |_{\hat{D}_k}}(g) \ge \rho_k$ for all $k\ge N$ and $\rho_k\to 1$ as $k\to \infty$, so $g$ is quasiperiodic, as desired.
\end{proof}

\subsection{Cohomology computation}
Denote the two coordinates of $\RR^2$ by $t_1,t_2$.  For the cohomology computation, it suffices to show that $f^*_{\mathrm{erg}}$ sends $y_i \mapsto c_0dt_i$ and $x_i \mapsto 0$, where $c_0=\frac{1-2^{-1/3}}{2}$.  This implies that
\[f^*_{\mathrm{erg}}(y_1 \wedge y_2)=c_0^2d\vol_{\RR^2} \neq 0=M(f^*_{\mathrm{erg}}x_1,f^*_{\mathrm{erg}}x_2,f^*_{\mathrm{erg}}u_{11},f^*_{\mathrm{erg}}u_{12},f^*_{\mathrm{erg}}u_{22}).\]

To compute $f^*_{\mathrm{erg}}y_i$, notice that for $\gamma$ a horizontal line in $[-R_n,R_n]^2$, we have
\[\int_\gamma f_n^*y_1=2^n, \qquad \int_\gamma f_n^*y_2=0.\]
The integrals over vertical lines in $[-R_n,R_n]^2$ are the same, but switched.  By Lemma \ref{lem:mu-squares} applied to the coordinates of $f^*y_i$, we have
\[f^*_{\mathrm{erg}}y_i=\left(\lim_{n \to \infty} \frac{2^n}{2R_n}\right)dt_i=\frac{1-2^{-1/3}}{2}dt_i.\]
On the other hand, for $x_i$, the integrals over both horizontal and vertical lines are $O(R_n^{2/3})$, and hence $f^*_{\mathrm{erg}}x_i=0$.

\section{A wrapping map to the hyperheisenberg manifold}
We now prove Theorem \ref{main:wrap}, restated as follows:
\begin{repthm}{main:wrap}
  There is a wrapping map from $\RR^7$ to the manifold $M$ obtained as the
  pullback
  \[\xymatrixcolsep{4pc}\xymatrix{
      M \ar[r] \ar[d]^p & S^7 \ar[d]^{\text{Hopf fibration}} \\
      S^2 \times S^2 \ar[r]^-{\text{degree 1}} & S^4.
    }\]
\end{repthm}
The proof is broadly similar to that of Theorem \ref{main:emb}, although the topology is somewhat more complicated.  We will define maps $F_n$ on a sequence of rectangles of dyadically increasing size, with each $F_n$ containing $2^{16}$ copies of $F_{n-1}$ along with some padding.  We fill in the padding in a controlled way using facts about the quantitative homotopy theory of $S^2 \vee S^2$, thought of as a subcomplex of a cell structure on $M$.  We then build a limiting wrapping map $f:\RR^7 \to M$ using the same method as in the previous section.


\subsection{Topology of the hyperheisenberg manifold}
The hyperheisenberg manifold $M$ is a fiber bundle with fiber $S^3$ over $S^2\times S^2$. We will build a cell complex homotopy equivalent to $M$, with cells corresponding to products of cells of $S^2 \times S^2$ and those of $S^3$.  Give each $k$-sphere the cell structure with one $0$-cell and one $k$-cell.  By definition, the fibration $p$ is trivial over $S^2 \vee S^2 \subset S^2 \times S^2$, giving an inclusion
\[i:S^3 \times (S^2 \vee S^2) \hookrightarrow M.\]
Let $K = i(S^3 \times (S^2 \vee S^2))$.

We construct a cell complex $X$ homotopy equivalent to $M$ by attaching $S^3 \times D^4$ to $K$ along its boundary; the attaching map is the pullback of the Hopf fibration under the quotient map $S^3 \times D^4 \to S^7$. As a result, $X$ has one cell each in degrees $0$, $3$, $4$, and $7$ and two in degrees $2$ and $5$.

To describe the gluing of the $4$-cell, note that it arises from pulling back the quotient map $q:(D^4,\partial D^4) \to (S^4,*)$. If we lift $q$ to the Hopf fibration, the lift sends $\partial D^4$ to the fiber $S^3$ with degree $1$. If we pull $q$ back to $S^2 \times S^2$, the pullback is the characteristic map of the $4$-cell of $S^2\times S^2$. Thus, the attaching map of the $4$-cell of $X$ is the sum of $[S^3]$ and the attaching map of $S^2\times S^2$.

We can write this in terms of a Whitehead product.
Denote by $a, b:S^2 \to S^2 \vee S^2$ the inclusions of the two copies of $S^2$.  Recall that the Whitehead product $[f,g]$ of maps $f:S^m \to X$ and $g:S^n \to X$ is the composition
\[S^{m+n-1} \xrightarrow{\text{attaching map of the top cell of }S^m \times S^n} S^m \vee S^n \xrightarrow{f \vee g} X.\]
Then the attaching map of the $4$-cell of $X$ is given by $[S^3]+[a,b]$.

From this we see that the cellular homology is trivial in degrees $3$ and $4$. In degree $2$, $H_2(X) = \ZZ^2 = \langle[a],[b]\rangle$, and in degree $5$, $H_5(X) = \ZZ^2$ is generated by the $5$-cells, which correspond to copies of $S^3\times S^2$. We denote these by $[a\times S^3]$ and $[b\times S^3]$; they are Poincar\'e dual to $[b]$ and $[a]$ respectively. Moreover, we have $\pi_2(M) \cong \ZZ^2$ generated by $a$ and $b$ and $\pi_3(M) \cong \ZZ^3$ generated by $[a,b]$ and the Hopf fibrations on $a$ and $b$.  The long exact sequence of a fibration shows that the rest of the homotopy groups of $M$ are finite.

Next, we construct a space $P$ which is homotopy equivalent to a punctured $M$. The attaching map of the $4$-cell can be taken to send one hemisphere of $\partial D^4$ to $S^3\subset X$ and one hemisphere to $[a,b]$. Therefore, $X^{(4)}$ deformation retracts to $S^2 \vee S^2$ via an elementary collapse of the $4$-cell. By the homotopy extension property, this collapse extends to a homotopy equivalence from $X^{(5)}$ to a cell complex with one $0$-cell, two $2$-cells, and two $5$-cells $e$, $f$ (corresponding to $[a\times S^3]$ and $[b\times S^3]$), which we call $P$. Since the $5$-cells of $X$ are attached along a Whitehead product of $[S^3]$ and $a$ or $b$, the $5$-cells $e$ and $f$ are attached via the maps $[a,[a,b]]$ and $[b,[a,b]]$, respectively. The identity map on the $2$-skeleton of $P$ extends to a homotopy equivalence $P \to X^{(5)}$, which we can compose with a homotopy equivalence $X \to M$ to get a map $j:P \to M$.

We take $[a]$ and $[b]$ to generate $H_2(P)$ and $[e]$ and $[f]$ to generate $H_5(P)$. Since $[a\times S^3]$ and $[b\times S^3]$ are Poincar\'e dual to $[b]$ and $[a]$ respectively, the cup product on $M$ pairs the duals $[a]^*$ and $[f]^*$ and the duals $[b]^*$ and $[e]^*$. 

Let $c : S^2\vee S^2\to S^2 \vee S^5$ be the map sending $a(S^2)$ to $S^2$ and sending $b(S^2)$ to the basepoint. Then $c \circ [a,[a,b]]$ and $c \circ [b,[a,b]]$ are null-homotopic, so we can extend $c$ to a map $\pi: P\to S^2\vee S^5$ such that $\pi(e) \subset S^2$ and $\pi\circ f$ has degree $1$ on $S^5$. 
Then the diagram
\[\xymatrixcolsep{4pc}\xymatrix{
    P \ar[r]^{j} \ar[d]^\pi & M \ar[d]^{([f]^*,[a]^*)} \\
    S^5 \vee S^2 \ar[r]^-{(1_{S^5},1_{S^2})} & K(\ZZ,5) \times K(\ZZ,2),
}\]
commutes up to homotopy since the pullbacks of cohomology classes agree.

Therefore, if $g:S^6 \to P$ is a map, then any extension of $j \circ g$ to $M$ must have degree $D$, where $\pi \circ g \simeq_{\QQ} D[\id_{S^5},\id_{S^2}]$.  This $D$ can be calculated as the linking number of preimages under $\pi \circ g$ of generic points in $S^5$ and $S^2$.


\subsection{Base case}
Since $\pi_6(M)$ and $\pi_7(M)$ are finite, we can attach $7$- and $8$-cells to $M$ to produce a space $\widehat M$ with $\pi_6(\widehat M)=\pi_7(\widehat M)=0$ such that the inclusion of $M$ is a rational homotopy equivalence through dimension $7$. We build a map $F_0:[-1,1]^7 \to \widehat M$ of degree $2$ by first constructing a map $g:\partial[-1,1]^7 \to P$ as above.  We describe this map explicitly via its action on certain subsets of the boundary of the cube.  The remainder of the boundary, outside of these subsets, is mapped to the basepoint of $P$.  We denote the coordinates of $[-1,1]^7$ by $x_1,\ldots,x_7$ and write $[N^\pm]$ for the $6$-dimensional faces $\{x_N=\pm 1\}$.  Also, given a permutation $\sigma \in S_7$, denote by $\rho_\sigma:\RR^7 \to \RR^7$ the function switching the coordinates according to $\sigma$.

By induction, we will build a map $\RR^7 \to M$ so that the homomorphism $H^*(M;\RR) \to \Lambda^*\RR^7$ obtained by averaging acts on the dual cohomology classes of the four cells by
\begin{equation}\label{eq:cohom-avg}
\begin{aligned}
    a^* &\mapsto \frac{1}{4}dx_1 \wedge dx_2 & b^* &\mapsto \frac{1}{4}dx_1 \wedge dx_3 \\
    f^* &\mapsto Cdx_3 \wedge dx_4 \wedge dx_5 \wedge dx_6 \wedge dx_7 &
    e^* &\mapsto -Cdx_2 \wedge dx_4 \wedge dx_5 \wedge dx_6 \wedge dx_7,
\end{aligned}
\end{equation}
where $C>0$ is a constant. In this spirit, we choose subsets of $\partial [-1,1]^7$ (``tubes'') given by
\begin{align*}
    T_a &= [0,1]^2 \times \partial [-1,1]^5 &
    T_b &= \rho_{(2\,3)}([-1,0]^2 \times \partial [-1,1]^5) \\
    T_f &= \partial [-1,1]^2 \times [0,1]^4 \times [-1,0] &
    T_e &= \rho_{(2\,3)}(\partial[-1,1]^2 \times [-1,0]^5).
\end{align*}
Note that $T_f$ and $T_e$ are homeomorphic to $S^1 \times D^5$ and $T_a$ and $T_b$ are homeomorphic to $D^2 \times S^4$. The interiors of the four subsets are disjoint, but $T_f$ links $T_a$ and $T_e$ links $T_b$ in $\partial [-1,1]^7$. 

We now specify the map $g$ on all faces other than $[7^-]$.  On each tube, let $\pi$ be the map collapsing the sphere direction.  We map $T_a$ and $T_b$ via $a \circ \pi$ and $b \circ \pi$, with the boundary going to the basepoint.  On $T_e$ and $T_f$, we similarly collapse the sphere direction and then compose with a degree $2$ map to the cells $e$ and $f$, respectively.  We choose this map so that the portions of $\partial T_e$ and $\partial T_f$ outside of the $[7^-]$ face are sent to the basepoint.  Then $[7^-] \cap T_e$ maps to $S^2 \vee S^2$ via $2[a,[a,b]] \circ \pi$, and similarly $[7^-] \cap T_f$ maps via $2[b,[a,b]] \circ \pi$.

\begin{remark}\label{rem:a-faces}
  A useful way to think about $g$ is to consider the faces of $[-1,1]^7$. For $A\subsetneq \{1,\dots, 7\}$ let an $A$-face be any face of $[-1,1]^7$ parallel to $\R^A$. Any $\{1,2\}$-face $\sigma$ is mapped by $a$, any $\{1,3\}$-face is mapped by $b$, any $\{3,4,5,6,7\}$-face by $2f$ (with $\sigma\cap [7^-]$ mapped by $2[b,[a,b]]$), and any $\{2,4,5,6,7\}$-face by $2e$ (with $\sigma\cap [7^-]$ mapped by $2[a,[a,b]]$). If $A$ contains one of these subsets, then $\sigma$ contains a cylinder whose cross-section is mapped by the corresponding map. If $A$ does not contain any of these subsets and is not contained in $[7^-]$, then $\sigma$ is mapped to the basepoint. 
\end{remark}

This defines $g$ on all of $\partial [-1,1]^7$ except the interior of $[7^-]$. We thus consider $g|_{\partial [7^-]}$: it is a map to $S^2 \vee S^2$ whose homotopy class is
\[2[a,[b,[a,b]]]+2[b,[a,[a,b]]].\]
By the Jacobi identity for Whitehead products, this is homotopic to $2[[a,b],[a,b]]$, which is trivial because $[a,b]$ is of odd degree.  Therefore, we can extend $g$ to the $[7^-]$ face via a nullhomotopy of the map on the boundary.  

Then $g$ sends all of $\partial [-1,1]^7$ except $[7^-]$ and the interiors of the $T_\bullet$'s to the basepoint. Therefore, when $N<7$, the maps on the $[N^+]$ and $[N^-]$ faces are the same. Since $g|_{[7^-]}$ is the same on opposite faces, we can factor it through a map $\eta:\RR^6/2\ZZ^6 \to S^2 \vee S^2$.

Independent of the choice of $\eta$, the linking number computation gives $\pi \circ g \simeq_\QQ 2[\id_{S^5},\id_{S^2}]$ and therefore any extension of $j \circ g$ to $M$ has degree $2$.  While it is not clear that such an extension exists, we can always extend $j \circ g$ to a map $F_0:[-1,1]^7 \to \widehat M$. 

Finally, we remark that on the faces $[6^\pm]$ and $[7^+]$, the map $F_0$ only depends on the first three coordinates, i.e., there is a map $\tau: \RR^3/2\ZZ^3 \to S^2\vee S^2$ such that
\begin{equation} \label{def:tau}
  F_0(\mathbf{x}) = \tau(x_1, x_2, x_3)\text{ 
for all }\mathbf{x} \in [6^\pm] \cup [7^+].
\end{equation}

\subsection{Inductive step}
Let $\mathbb T_n=\RR^5/2 \cdot 4^n\ZZ^5$.  Let $Q_n=\mathbb T_n \times [-R_n,R_n]^2$, where $R_n$ is given inductively by
\[R_0=1, \qquad S_n=4^n, \qquad R_n=8R_{n-1}+S_n.\]
Then $R_n\approx 8^n$ and $\vol Q_n \approx 4^{5n} 8^{2n} \approx 2^{16n}$. We denote the subsets of $\partial Q_n$ with the coordinate $x_N$ fixed by $[N^\pm]_n$ $(N=6,7)$. Let $\tJ_n^- = \mathbb{T}_n \times [-S_n,S_n] \times \{-R_n\}$ be the middle strip of $[7^-]$.

Now suppose we have a $C$-Lipschitz map $F_n:Q_n \to \widehat M$ of degree $2^{16n+1}$, where $C$ (independent of $n$) will be determined later.  We assume the following additional inductive hypotheses:
\begin{enumerate}[(H1), series=hypos]
    \item $F_n$ maps $\partial Q_n$ to $S^2 \vee S^2$.
    \item \label{hyp:34} Let $\tau: \RR^3/2\ZZ^3 \to S^2\vee S^2$ be as in \eqref{def:tau}. Then 
    \[F_n(\mathbf{x}) = \tau(x_1, x_2, x_3)\text{ 
for all }\mathbf{x} \in \partial Q_n \setminus \tJ_n^-.\]
    This holds when $n=0$ because $\tJ_0^- = [7^-]$.
    
\end{enumerate}
Consequently, we could tile $\RR^7$ by copies of $F_n$ to produce a map which is continuous except on translates of $\tJ_n^-$. We avoid this discontinuity by constructing $F_{n+1}$ out of $2^{16}$ copies of $F_n$ plus a little space to propagate errors from copies of $\tJ_n^-$ to $\tJ_{n+1}^-$.

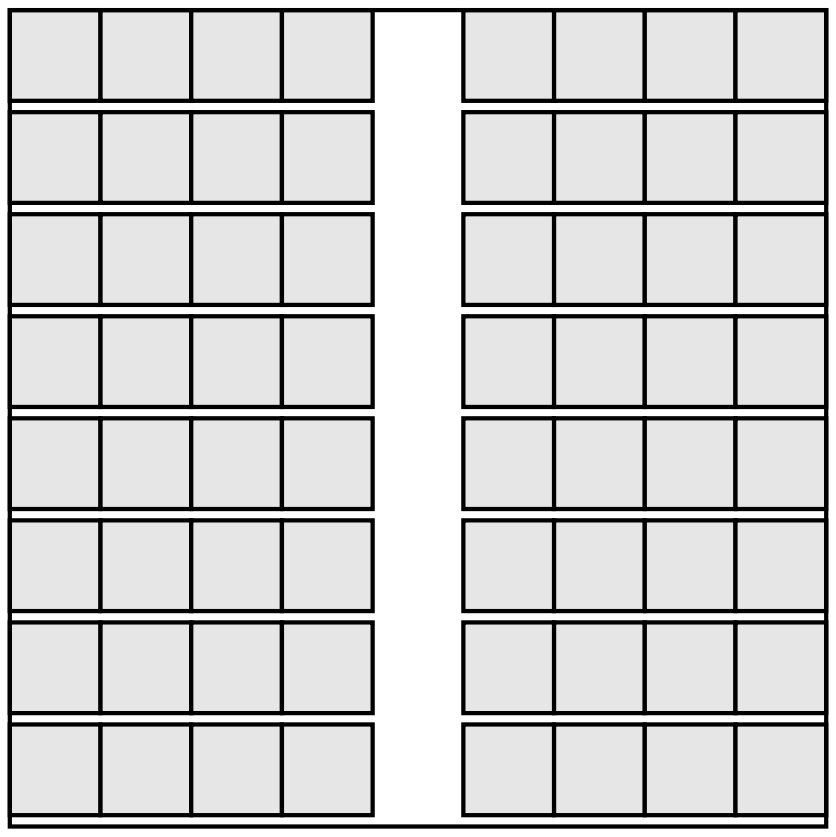
\begin{figure}
      \centering
      \begin{tikzpicture}[scale=0.6]
      \foreach \x in {0, 1, 2, 3, 5, 6, 7, 8} 
        \foreach \y in {0,1,2,3,4,5,6,7} { 
            \filldraw[thick, fill=gray!20] (\x, \y * 1.125 + .125) rectangle (\x + 1, \y * 1.125 + 1.125);
        }
        \draw[thick] (0,0) rectangle (9,9);
      \end{tikzpicture}
      \caption{We divide the $x_6 x_7$-plane in $Q_{n+1}$ into $64$ squares and their complement $\tI$.}
      \label{fig:I-64}
\end{figure}

That is, we construct $F_{n+1}$ by dividing $[-R_{n+1}, R_{n+1}]^2$ into a grid of 64 translates of $[-R_{n}, R_{n}]^2$ as in Figure~\ref{fig:I-64}. Squares are spaced $\frac{1}{4} S_{n+1}$ apart in the $x_7$-direction, with an additional gap of $\frac{1}{4} S_{n+1}$ between the last square and the lower boundary $\{x_7 = -R_{n+1}\}$, and squares are flush against each other in the $x_6$-direction, except for a central aisle of width $2S_{n+1}$. Let $v_1,\dots, v_{64}$ be the centers of these squares.

Each of the 64 squares corresponds to a translate of $\mathbb T_{n+1} \times [-R_n,R_n]^2$. This is a $4^5$-fold cover of $Q_n$, and we define $F_{n+1}$ to be a cover of $F_n$ on this set. This gives a total of $64\cdot 4^5 = 2^{16}$ copies of $F_n$ inside $F_{n+1}$.


Let $\tI\subset [-R_{n+1},R_{n+1}]^2$ be the complement of the squares.
It remains to define $F_{n+1}$ on
\[V=\mathbb T_{n+1} \times \tI.\]
Inside $\tI$, we fix a rectangle
\[P=[-S_{n+1},S_{n+1}] \times [-R_{n+1},-R_{n+1}+\tfrac{1}{8}S_{n+1}].\]
Call its upper and lower side $P^+$ and $P^-$; then $\tJ_{n+1}^- = \mathbb{T}_{n+1}\times P^-$ and we define $\tJ_{n+1}^+ = \mathbb{T}_{n+1}\times P^+$. We divide $P^+$ into $64$ equal intervals and fix $64$ tubes of thickness $O(S_n)$, which we think of as bilipschitz images of rectangles. Each tube leads from the copy of $P^-$ in one of the squares to one of the intervals in $P^+$. Let $Y$ be the union of these tubes.

Outside $\mathbb T_{n+1} \times (P \cup Y)$ and the repetitions of $F_n$, we set
\begin{equation}\label{eq:fn-tau}
  F_{n+1}(\mathbf x)=\tau(x_1,x_2,x_3).
\end{equation}
In particular, it does not depend on $x_6$ or $x_7$.  On $\mathbb T_{n+1} \times Y$, we set $F_{n+1}$ to depend only on the cross-sectional coordinate; since it is already fixed on one side, this is well-defined and agrees with $\tau(x_1,x_2,x_3)$ on the boundaries of the tubes. 

It remains to define the map on $\mathbb T_{n+1} \times P$. By \ref{hyp:34}, $F_n(\mathbf{x}) = \tau(x_1, x_2, x_3)$ on $\partial \tJ_n^-$, so $F_n|_{\tJ_n^-}$ factors through a map from $\mathbb{U}_n = \RR^6/2 \cdot 4^n\ZZ^6$ to $S^2 \vee S^2$. We call this map $\eta_n$. Then $F_{n+1}|_{\tJ_{n+1}^+}$ consists of copies of $\eta_n$ arranged in a grid. That is, if $p_{n+1}: \mathbb{U}_{n+1} \to \mathbb{U}_n$,
\begin{equation}\label{eq:def:p}
  p_{n+1}(\mathbf{x}) = (x_1,\dots, x_5, 16 x_6) \bmod{2\cdot 4^n},
\end{equation}
then $p_{n+1}$ is a degree $4^5\cdot 64 = 2^{16}$ covering map and $F_{n+1}|_{\tJ_{n+1}^+} =  \eta_n \circ p_{n+1}$. Thus, $F_{n+1}$ must send $\mathbb T_{n+1} \times P$ to a homotopy between $\eta_n \circ p_{n+1}$ and $\eta_{n+1}$ that is constant on $\partial \tJ_{n+1}^+$.

The main difficulty with constructing the $\eta_{n}$'s is that, by induction, $\eta_n$ is homotopic to the composition of $\eta_0 = \eta$ with a degree $2^{16n}$ covering map. Since $\vol \tJ_n^- \approx 2^{12 n}$, the copies of $\eta$ in $\eta_n$ must be highly compressed. 

We will construct these compressed maps using the scalability of $S^2\vee S^2$ and the shadowing principle of \cite{scal}. Recall that $\eta_0 = \eta$ is constructed by filling a map to $S^2\vee S^2$ whose homotopy class is $2[a,[b,[a,b]]]+2[b,[a,[a,b]]]$. If $v_k: S^2 \vee S^2 \to S^2 \vee S^2$ is a map of degree $k =2^{4n}$ on each sphere, then $v_*$ multiplies $[a,[b,[a,b]]]$ and $[b,[a,[a,b]]]$ by $2^{16n}$. Since this only increases the Lipschitz constant by roughly $2^{2n}$, this lets us compress the copies of $\eta$. In practice, $\eta_n$ is not homotopic to $v\circ \eta_0$, but these maps are almost the same from the point of view of rational homotopy theory. In the next section, we will construct homomorphisms of differential graded algebras (DGAs) corresponding to the maps $\eta_n$ and homotopies between these homomorphisms.

\subsection{Quantitative rational homotopy theory}\label{sec:qrht}

We recall some facts about the rational and quantitative homotopy theory of $S^2 \vee S^2$.  We refer to \cite{GrMo,FHT} for general introductions to rational homotopy theory and \cite{PCDF,scal} for treatments focused on quantitative aspects.

Rational homotopy theory provides a way of translating the topology of simply connected spaces into algebraic language, which preserves all rational homotopy information.  There are several equivalent such languages, but the main one we will use is that of differential graded algebras (DGAs), as developed by Sullivan \cite{SulLong}.

A DGA is a graded-commutative algebra over a field $\mathbb F$ equipped with a differential satisfying the graded Leibniz rule.  A prototypical example of a DGA is the algebra of smooth differential forms on a manifold.  Another example, developed by Sullivan, is the \emph{minimal DGA} $\mathcal M_X^*(\mathbb F)$ of a simply connected space $X$ of finite type; as a graded algebra, this is the free graded-commutative algebra generated in degree $n$ by the groups $\Hom(\pi_n(X),\mathbb F)$, and the differential is determined by the $k$-invariants of the Postnikov tower of $X$.  Sullivan showed that if $X$ is a manifold or, more generally, a cellwise Riemannian complex, then there is a \emph{quasi-isomorphism} (a homomorphism which induces an isomorphism on cohomology) $m_X:\mathcal M_X^*(\RR) \to \Omega^*(X)$ known as the \emph{minimal model} of $X$, where $\Omega^*(X)$ is the complex of flat forms on $X$.
In the rest of the text, we work over real coefficients and write $\mathcal M_X^*$ for $\mathcal M_X^*(\RR)$.

In our case, the rational homotopy groups of $S^2 \vee S^2$ form a free graded Lie algebra whose Lie bracket is the Whitehead product, and the Sullivan minimal DGA $\mathcal M_{S^2 \vee S^2}^*$ consists of dual elements with differential dual to this Lie bracket. The first few generators are
\begin{align*}
    &\deg=2&&y_a, y_b & dy_a &= \mathrlap{dy_b=0} \\
    &\deg=3&&y_{a^2},y_{ab},y_{b^2} & dy_{a^2} &= y_a^2, & dy_{ab} &= y_ay_b, & dy_{b^2} &= y_b^2 \\
    &\deg=4&&y_{a^2b}, y_{ab^2} & dy_{a^2b} &= \mathrlap{y_{a^2}y_b-y_ay_{ab},} &&& dy_{ab^2} &= y_ay_{b^2}-y_{ab}y_b \\
    &\deg=5&&y_{a^2b^2}, \ldots & dy_{a^2b^2}&=\mathrlap{y_{a^2b}y_b+y_{a^2}y_{b^2}-y_ay_{ab^2}, \ldots}
\end{align*}
The minimal model $m_{S^2 \vee S^2}:\mathcal M_{S^2 \vee S^2} \to \Omega^*(S^2 \vee S^2)$ is the map that sends $y_a$ and $y_b$ to normalized volume forms of the two spheres and all higher-dimensional generators to zero.

The map $\eta: \mathbb{U}_0 \to S^2 \vee S^2$ induces a map $\eta^* m_{S^2 \vee S^2}: \mathcal M_{S^2 \vee S^2} \to \Omega^*(\mathbb{U}_0)$ that sends higher-dimensional generators to zero, but is complicated in lower degrees. We can simplify it by applying a \emph{DGA homotopy}. Given two DGA homomorphisms $\ph,\psi:\mathcal A \to \Omega^*X$, a DGA homotopy between them is a homomorphism $\Phi:\mathcal A \to \Omega^*X \otimes (t,dt)$ that restricts to $\ph$ at $t=0$ and to $\psi$ at $t=1$, where $(t,dt)$ is the algebra of polynomial forms on the real line, see \cite[Ch.\ 11]{GrMo}. We will view $\Omega^*X \otimes (t,dt)$ as a subalgebra of $\Omega^*(X\times [0,1])$, and all of the forms we construct will be polynomial in $t$.

We will show that $\eta^* m_{S^2 \vee S^2}$ is DGA-homotopic to a map $\ph^L: \mathcal M_{S^2 \vee S^2} \to \Lambda^*\RR^6$, where $\Lambda^*\RR^6$ is the algebra of constant forms on $\mathbb{U}_0$; in the next section, we will use $\ph^L$ to construct the $\eta_n$'s and Lipschitz homotopies between them.

We first construct such a DGA map for the map $\tau: \RR^3/2\ZZ^3 \to S^2\vee S^2$ defined in \eqref{def:tau}.
\begin{lem} \label{lem:tau}
    There is a DGA homotopy $\Psi:\mathcal M_{S^2 \vee S^2} \to \Omega^*(\RR^3/2\ZZ^3 \times [0,1])$ between $\tau^*m_{S^2 \vee S^2}$ and the homomorphism $\psi$ given by
    \[\psi(y_a)=\frac{1}{4}dx_1 \wedge dx_2, \qquad \psi(y_b)=\frac{1}{4}dx_1 \wedge dx_3,\]
    with all other generators going to $0$.
\end{lem}

\begin{proof}
  Recall that $\tau$ sends all of $\RR^3/2\ZZ^3$ to the basepoint except for two cylinders, one in the $x_3$-direction whose cross-section is sent to $a$ and one in the $x_2$-direction whose cross-section is sent to $b$. Since $\mathcal M_{S^2 \vee S^2}$ is a minimal DGA, homotopy is an equivalence relation on maps \cite[Cor.\ 11.4]{GrMo}. Therefore, we can construct $\Psi$ by concatenating two homotopies.

  For any exact form $\alpha$, let $\Prim(\alpha)$ denote an arbitrary primitive of $\alpha$, and let
  \[\psi_0(y_a)=\frac{1}{2}\chi_{x_1 \geq 0}dx_1 \wedge dx_2 \qquad \psi_0(y_b)=\frac{1}{2}\chi_{x_1 \leq 0}dx_1 \wedge dx_3.\]
  Letting $x_1, x_2, x_3$, and $t$ be the coordinates of $\RR^3/2\ZZ^3 \times [0,1]$, we set
    \begin{align*}
        \Psi_0(y_a) &= t\psi_0(y_a)+(1-t)\tau^*m_{S^2 \vee S^2}(y_a)+dt \wedge \Prim(\psi_0(y_a)-\tau^*m_{S^2 \vee S^2}(y_a)) \\
        \Psi_0(y_b) &= t\psi_0(y_b)+(1-t)\tau^*m_{S^2 \vee S^2}(y_b)+dt \wedge \Prim(\psi_0(y_b)-\tau^*m_{S^2 \vee S^2}(y_b)).
    \end{align*}
    If we choose the primitives to be supported on $\{x_1 \geq 0\}$ and $\{x_1 \leq 0\}$, respectively, then $\Psi_0(y_a)\wedge \Psi_0(y_b)=0$, so we can send all the other generators to $0$. This is a DGA homotopy from $\tau^*m_{S^2 \vee S^2}$ to $\psi_0$.

    Now we homotope $\psi_0$ to $\psi$:
    \begin{align*}
        \Psi_1(y_a) &= t\psi(y_a)+(1-t)\psi_0(y_a)+\frac{1}{4}\lvert x_1 \rvert dt \wedge dx_2 \\
        \Psi_1(y_b) &= t\psi(y_b)+(1-t)\psi_0(y_b)-\frac{1}{4}\lvert x_1 \rvert dt \wedge dx_3.
    \end{align*}
    Again, $\Psi_1(y_a)\wedge\Psi_1(y_b)=0$ and we can send all the other generators to $0$ to get a DGA homotopy from $\psi_0$ to $\psi$. By transitivity, $\tau^*m_{S^2 \vee S^2}$ is homotopic to $\psi$.
\end{proof}

We use a similar argument to construct a DGA map homotopic to $\eta^*m_{S^2 \vee S^2}$.
\begin{lem} \label{lem:eta}
  There is a linear map $L:\Hom(\pi_6(S^2 \vee S^2),\RR) \to \RR$ such that there is a DGA homotopy between $\eta^*m_{S^2 \vee S^2}:\mathcal M_{S^2 \vee S^2} \to \Omega^*(\RR^6/2\ZZ^6)$ and the homomorphism $\ph^L$ given by
  \begin{align*}
    \ph^L(y_a) &= \frac{1}{4} dx_1 \wedge dx_2, & \ph^L(y_b) &= \frac{1}{4} dx_1 \wedge dx_3, \\
    \ph^L(y_{ab^2}) &= \frac{1}{8}dx_3 \wedge dx_4 \wedge dx_5 \wedge dx_6, & \ph^L(y_{a^2b}) &= -\frac{1}{8}dx_2 \wedge dx_4 \wedge dx_5 \wedge dx_6,
  \end{align*}
  on generators of degrees $2$ and $4$; by
  \[\ph^L(y)=L(y)d\vol \]
  on generators of degree $6$; and sending all other generators to $0$.  On the set $\{x_6=1\}$, this homotopy restricts to $(\pi_{123} \times \id_{[0,1]})^*\Psi$, where $\Psi$ is as in Lemma \ref{lem:tau}. 
\end{lem}

In the notation of Remark~\ref{rem:a-faces}, $\ph^L(y_a)$ integrates to $1$ on any $\{1,2\}$-face of $[-1,1]^7$ and $\ph^L(y_b)$ integrates to $1$ on any $\{1,3\}$-face, corresponding to the fact that $\eta$ restricts to $a$ and $b$ on these faces. Likewise, $\eta$ restricts to $2[b,[a,b]]$ on $\{3,4,5,6\}$-faces, so $\ph^L(y_{ab^2})$ must integrate to $2$ on these faces, and similarly for $\ph^L(y_{a^2b})$ on $\{2,4,5,6\}$-faces.
  
\begin{proof}
  We view $\RR^6/2\ZZ^6$ as the quotient of $[7^-]$. 
  Let $\sigma$ be a $5$-cell of $\RR^6/2\ZZ^6$. Then $\eta$ sends all of $\sigma$ to the basepoint except for the intersections $T_\bullet \cap \sigma$. Each of these tubes intersects $\sigma$ in at most a cylinder, and $\eta$ sends cross-sections of these cylinders to $a$, $b$, $2[a,[a,b]]$, and $2[b,[a,b]]$. Therefore, one can use the same technique as in Lemma \ref{lem:tau} to build the homotopy on the $5$-skeleton of the $6$-torus.

  To extend to the $6$-cell, we first remark that the formula for $\ph^L$ actually defines a homomorphism for every $L$ because $\ph^L(dy_{a^2b^2})=0$.  Then we use obstruction theory for DGA maps, see \cite[\S11]{SulLong} or \cite[Ch.~10]{GrMo}: the obstruction to building a homotopy to the homomorphism $\ph^0$ lies in $\pi_6(S^2 \vee S^2) \otimes \RR$, and we can make it vanish by using the appropriate map $L$.
\end{proof}

Recall that our goal is to construct maps $\eta_n$ such that $\eta_{n+1}$ is homotopic to $\eta_n \circ p_{n+1}$, where $p_{n+1}$ is the cover defined in \eqref{eq:def:p}. Lemma~\ref{lem:eta} makes it straightforward to construct DGA homomorphisms with a similar property. That is, we let $\ph_n: \mathcal M_{S^2 \vee S^2} \to \Lambda^* \RR^6$,
\begin{align*}
  \ph_n(y_a) &= \frac{1}{4} dx_1 \wedge dx_2, & \ph_n(y_b) &= \frac{1}{4} dx_1 \wedge dx_3, \\
  \ph_n(y_{ab^2}) &= 2^{4n-3}dx_3 \wedge dx_4 \wedge dx_5 \wedge dx_6, & \ph_n(y_{a^2b}) &= -2^{4n-3}dx_2 \wedge dx_4 \wedge dx_5 \wedge dx_6, \\
  \ph_n(y) &= 2^{4n}L(y)d\vol\mathrlap{\qquad (\deg y=6\text{, $L$ as in Lemma \ref{lem:eta}})}.
\end{align*}
We have $\ph_0 = \ph^L$ and $\ph_{n+1} = p_{n+1}^*\ph_n$, so if $\eta_{n+1}$ is homotopic to $\eta_n \circ p_{n+1}$, then it must satisfy the following hypothesis.
\begin{enumerate}[resume*=hypos]
\item \label{hyp:Phi} The map $\eta_n^*m_{S^2 \vee S^2}$ is homotopic to $\ph_n$ via a DGA homotopy
  \[\Phi_n:\mathcal M_{S^2 \vee S^2} \to \Omega^*(\mathbb{U}_n \times [0,1]).\]
\end{enumerate}

\subsection{Constructing homotopies using the shadowing principle}

In the previous section, we constructed DGA homomorphisms and homotopies $\ph_n$ and $\Phi_n$ corresponding to the desired maps $\eta_n$ and homotopies between them. In order to go from maps of DGAs to maps of spaces, we will apply the shadowing principle from \cite{scal}.

The shadowing principle allows us to construct genuine maps from DGA homomorphisms when the target space is \emph{scalable}. Scalability is a strengthening of \emph{formality}. A DGA is \emph{formal} if it is quasi-isomorphic to its cohomology ring, thought of as a DGA with zero differential.  Roughly, this is equivalent to having no nontrivial higher cohomology operations.  A simply connected space is formal if its minimal model (equivalently, its algebra of differential forms) is formal. In particular, $S^2\vee S^2$ is formal, but $M$ is not, since it has nontrivial Massey products. 

A simply connected finite complex $Y$ is scalable if it is formal and if there is a $C>0$ and a logarithmically dense set of $p\in \mathbb{N}$ such that for each $p$, there is a $C(p+1)$-Lipschitz map $w_p:Y\to Y$ such that $w_p^*$ acts as multiplication by $p^n$ on $H^n(Y;\RR)$. For $S^2\vee S^2$, we can take $w_p$ to be a map of degree $p^2$ on each sphere. 

Equivalently, see \cite[\S3]{HaSt}, a minimal DGA is formal if it admits a second grading which coincides with the original one on cohomology and with respect to which the differential is of degree zero.  Given a formal minimal DGA $\mathcal A=\Lambda_{k=2}^\infty V_k$, denote by $U_i,i=0,1,\ldots$ the subspaces comprising this second grading. Then, given a homomorphism $\ph:\mathcal A \to \Omega^*X$, where $X$ is a Riemannian manifold or simplicial complex, define
\[\Dil^U(\ph)=\max_{\substack{2 \leq k \leq \dim X\\2 \leq i \leq 2\dim X-2}} \lVert \ph|_{V_k \cap U_i} \rVert_{\mathrm{op}}^{1/i}.\]
This quantity is called the \emph{$U$-dilatation} of $\ph$.

In the case $Y = S^2 \vee S^2$, $V_k$ consists of the generators $y_\bullet$ defined in Section~\ref{sec:qrht}. The $U$-degree of $y$ corresponds to its growth under $w_p$; we have $\deg_U(y) = 2 \deg(y) - 2$ and $w_p^*(y) = p^{\deg_U(y)} y$ for any generator $y$. That is,
\[\Dil^U(\ph)=\max_{k} \lVert \ph|_{V_k} \rVert_{\mathrm{op}}^{1/(2k-2)}.\]

Now we can state the version of the shadowing principle that we will use.
The original result was stated for $X$ a simplicial complex, but the proof works for any complex of cells with uniform geometry; in our setting, cube complexes are the most natural.  The version here is slightly stronger than the statement we quote but easily falls out of the original proof.
\begin{thm}[{Improved shadowing principle for scalable targets \cite[Lemma 8.3]{scal}}] \label{shadow+}
  Let $X$ be a cube complex equipped with the length metric in which every cube is a standard unit cube, and let $A\subset X$ be a subcomplex. Let $Y$ be a scalable compact Riemannian manifold or simplicial complex.  There is a constant $C_{\mathrm{shadow}}=C_{\mathrm{shadow}}(\dim X,Y)\ge 1$ such that the following holds.  Let $L>0$ and let $\ph:\mathcal M_Y^* \to \Omega^*X$ be a homomorphism. Let $f:X \to Y$ be a map and $\Phi:\mathcal M_Y^* \to \Omega^*(X \times [0,1])$ be a DGA homotopy from $f^*m_Y$ to $\ph$. Suppose that 
  \begin{enumerate}[(i)]
  \item $f|_A$ is $L$-Lipschitz; 
  \item $\Dil^U(\ph) \leq L$;
  \item $\Dil^U(\Phi|_{A \times [0,1]}) \leq L$.
  \end{enumerate}
  Then there are a map $g:X \to Y$ and a DGA homotopy   $\Psi:\mathcal M_Y^* \to \Omega^*(X \times [0,1])$ from $g^*m_Y$ to $\ph$ such that
  \begin{enumerate}[(i)]
  \item $g$ is $C_{\mathrm{shadow}}(L+1)$-Lipschitz;
  \item $\Dil^U(\Psi) \leq C_{\mathrm{shadow}}(L+1)$ and $\Psi$ coincides with $\Phi$ on $A \times [0,1]$;
  \item $g$ is homotopic to $f$ relative to $A$ via a homotopy $F:X \times [0,1] \to Y$.
  \end{enumerate}

  We can summarize these relationships in the following diagram:
  \begin{center}
  \begin{tabular}{ccc}
  $f$ & $\sim_{\text{DGA}}$ & $\ph$ \\
    \rotatebox{90}{$\sim$} && \rotatebox{90}{$=$} \\
$g$ & $\sim_{\text{DGA}}$ & $\ph$,
\end{tabular}
  \end{center}
  where $f \sim_{\text{DGA}} \ph$ denotes the DGA homotopy from $f^*m_Y$ to $\ph$, and this square can be filled by a second-order homotopy. That is, the equality $\ph=\ph$ corresponds to the DGA homotopy $\pi_X^* \circ \ph$, where $\pi_X$ is the projection from $X\times [0,1]$, and there is a DGA homotopy $\Upsilon: \mathcal M_Y^* \to \Omega^*(X \times [0,1]^2)$ from $F^*m_Y$ to $\pi_X^* \circ \ph$ that agrees with $\Phi$ and $\Psi$ on $X\times \{0\}$ and $X\times \{1\}$ and agrees with $\Phi|_{A\times [0,1]}$ and $\Psi|_{A\times [0,1]}$ on $A\times [0,1]^2$.

  
\end{thm}

  


We will apply this to the DGA map $\ph_n: \mathcal M_{S^2 \vee S^2} \to \Lambda^* \RR^6$ to construct the $\eta_n$'s. It is convenient to give all of the $\eta_n$'s the same domain; we let $\mathbb{U} = \RR^6/2 \ZZ^6$ with metric $d$ and write $\mathbb{U}_n = (\mathbb{U}, 4^nd)$. Let $\hat{x}_1,\dots, \hat{x}_6$ be coordinates on $\mathbb{U}$; in these coordinates, 
\begin{align*}
  \ph_n(y_a) &= 2^{4n-2} d\hat{x}_1 \wedge d\hat{x}_2, & \ph_n(y_b) &= 2^{4n-2} d\hat{x}_1 \wedge d\hat{x}_3, \\
  \ph_n(y_{ab^2}) &= 2^{12n-3}d\hat{x}_3 \wedge d\hat{x}_4 \wedge d\hat{x}_5 \wedge d\hat{x}_6, & \ph_n(y_{a^2b}) &= -2^{12n-3}d\hat{x}_2 \wedge d\hat{x}_4 \wedge d\hat{x}_5 \wedge d\hat{x}_6, \\
  \ph_n(y) &= 2^{16n}L(y)d\vol\mathrlap{\qquad (\deg y=6\text{, $L$ as in Lemma \ref{lem:eta}})},
\end{align*}
and for sufficiently large $n$,
\begin{equation}\label{eq:dil-ph}
  \Dil^U(\ph_n) = \max \bigl\{2^{\frac{4n-2}{2}}, 2^{\frac{12n-3}{6}}, 2^{\frac{16n}{10}}\lVert L \rVert_{\mathrm{op}}^{1/10}\bigr\} = 2^{-1/2} \cdot 4^n.
\end{equation}

Let 
\[A = \{\hat{\mathbf{x}} : \hat{x}_6 = 1\}\subset \mathbb U\]
and let $\hat{\pi}_n(\mathbf{\hat{x}}) = (4^{n}\hat{x}_1, 4^{n}\hat{x}_2, 4^{n}\hat{x}_3)$.
Then $A$ corresponds to $\partial \tJ_n^-$ for $\eta_n$, so if $\eta_n$ satisfies \ref{hyp:34}, then 
\[\eta_n(\hat{\mathbf{x}}) = \tau(4^{n}\hat{x}_1, 4^{n}\hat{x}_2, 4^{n}\hat{x}_3) = \tau(\hat{\pi}_n(\hat{\mathbf{x}}))\]
for all $\hat{\mathbf{x}}\in A$. We use this to state our final hypothesis on $\Phi_n$:
\begin{enumerate}[resume*=hypos]
\item \label{hyp:phi-a} Let $\Psi$ be the DGA homotopy from Lemma~\ref{lem:tau}. 
  Then
  \[\Phi_n|_{A\times [0,1]} = \hat{\pi}_n^* \Psi.\]
\end{enumerate}

When $n=0$, we can take $\eta_0 = \eta$ and take $\Phi_0$ to be the homotopy in Lemma~\ref{lem:eta}. 
Let $n\ge 0$ and suppose, by induction, that we have constructed $\eta_n$ and $\Phi_n$ satisfying the hypotheses. Let $p_{n+1}$ be as in \eqref{eq:def:p}. In the coordinates on $\mathbb{U}$, we have $p_{n+1} = p$, where $p: \mathbb{U} \to \mathbb{U}$,
\[p(\hat{\mathbf{x}}) = (4 \hat{x}_1,\dots, 4 \hat{x}_5, 64 \hat{x}_6).\]
Let $\tilde{\eta}_n = \eta_n \circ p$.
We wish to construct a map $\eta_{n+1}$ which is homotopic to $\tilde{\eta}_n$ via a homotopy $G_n: \mathbb{U} \times [0,1] \to S^2\vee S^2$ which fixes points in $A$. Furthermore, there should be a $C>0$ such that $\Lip(\eta_n) \le C4^n$ and $\Lip(G_n) \le C4^n$ for all $n$. 

We apply the shadowing principle twice. First, we construct $\eta_{n+1}$. Let $\Phi_n$ be a DGA homotopy from $\eta_n^*m_{S^2 \vee S^2}$ to $\ph_n$ as in \ref{hyp:Phi}. Then $\widetilde{\Phi}_n = p^* \Phi_n$ is a DGA homotopy from $\tilde{\eta}_n^*m_{S^2 \vee S^2}$ to $p^*\ph_n = \ph_{n+1}$. We apply Theorem~\ref{shadow+} to $\tilde{\eta}_n$ and $\widetilde{\Phi}_n$ to obtain $\eta_{n+1}: \mathbb{U} \to S^2\vee S^2$ and a DGA homotopy $\Phi_{n+1}$ from $\eta_{n+1}^*m_Y$ to $\ph_{n+1}$. Further, $\tilde{\eta}_n$ is homotopic to $\eta_{n+1}$ relative to $A$ via a homotopy $F: \mathbb{U}\times [0,1] \to S^2\vee S^2$.

Let
\begin{align*}
  L 
  & = \max \{\Lip(\tilde{\eta}_n|_A, \Dil^U(\ph_{n+1}), \Dil^U(\widetilde{\Phi}_{n}|_{A\times [0,1]})\} \\
  &\le \max \{4^{n+1} \Lip(\tau), 4^{n+1}, \Dil^U(\hat{\pi}_{n+1}^* \Psi)\} \le 4^{n+1} L_0,
\end{align*}
where
\[L_0 = \max\{\Lip(\tau), 1, \Dil^U(\Psi), \Lip(\eta_0)\}.\]
The bounds in Theorem~\ref{shadow+} imply that for sufficiently large $n$,
\begin{equation}\label{eq:lip-eta}
  \Lip(\eta_{n+1}) \le C_{\mathrm{shadow}}(4^{n+1}L_0+ 1)
\end{equation}
and $\Dil^U(\Phi_{n+1})\le C_{\mathrm{shadow}}(4^{n+1}L_0+ 1)$, but they do not bound $\Lip(F)$. Note that, by our  choice of $L_0$, these bounds hold for $\eta_0$ and $\Phi_0$ as well.

Let $\Upsilon$ be the second-order homotopy from $F^*m_{S^2\vee S^2}$ to $\pi_{\mathbb{U}}^* \circ \ph_{n+1}$
constructed in Theorem~\ref{shadow+}. 
We construct a Lipschitz homotopy by applying the shadowing principle to $F$ and $\Upsilon$. Let
\[A' = (A\times [0,1]) \cup (\mathbb{U}\times \{0,1\}).\]
Then
\[\Lip(F|_{A'})\le \max\{\Lip(\tilde{\eta}_n),\Lip(\eta_{n+1})\} \le 64 C_{\mathrm{shadow}}(4^{n+1}L_0+ 1)\lesssim 4^n\]
and
\[\Dil^U(\pi_{\mathbb{U}}^* \circ \ph_{n+1}) = \Dil^U(\ph_{n+1}) \le 4^{n+1}.\]
By \ref{hyp:phi-a}, 
\begin{align*}
  \Dil^U(\Upsilon|_{A'}) 
  &\le \max\{64 \Dil^U(\Phi_{n}), \Dil^U(\Phi_{n+1}), \Dil^U(\Phi_{n+1}|_{A\times [0,1]})\} \\ 
  &\le \max\{64 C_{\mathrm{shadow}}(4^{n+1}L_0+ 1), 4^{n+1} \Dil^U(\Psi)\} \lesssim 4^n.
\end{align*}
Therefore, we can use Theorem~\ref{shadow+} to construct a map $G_n: \mathbb{U}\times [0,1] \to S^2\vee S^2$ that agrees with $F$ on $A'$ and satisfies $\Lip(G_n)\lesssim 4^n$. This is a homotopy from $\tilde{\eta}_n$ to $\eta_{n+1}$ that fixes points in $A$, and there is a $C>0$ such that $\Lip(G_n)\le C4^n$ for all $n$, as desired.

Finally, we construct $F_{n+1}$. Previously, we defined $F_{n+1}$ on all of $Q_{n+1}$ except for $\mathbb T_{n+1} \times P$. We let
\[F_{n+1}(\mathbf{x}) = G_n(4^{-(n+1)}x_1,\dots, 4^{-(n+1)}x_6, 8\cdot 4^{-(n+1)}(x_7+R_{n+1})).\]
Since $\Lip(G_n)\lesssim 4^n$ for all $n$, we have $\Lip(F_{n})\lesssim 1$ for all $n$.

\subsection{Removing finite-order obstructions}
So far we have maps $F_n:Q_n \to \widehat M$.  By construction, they map to $M$ outside the interiors of the $2^{16n}$ cubes of side length $2$ which map via $F_0$.  Now we show that we can deform these maps into $M$ at the cost of a constant increase in the Lipschitz constant.  We recall that $\pi_6(M)$ is finite, so we can choose representatives for each homotopy class based at some base point $y_0$ with a uniform bound on the Lipschitz constant.  Moreover, since $M$ is compact and simply connected, there is a uniform $C_0$ such that every $1$-Lipschitz path in $M$ has a $C_0$-Lipschitz homotopy to the base point; if the path has length $\geq 1$, such a homotopy can be constructed relative to predetermined paths from the endpoints \cite[Theorem A]{SieW}.

We start with the obstruction $\alpha \in \pi_6(M)$ to extending $F_0|_{\partial[-1,1]^7}$ to a map from the whole cube to $M$.  We can remove that obstruction by modifying the map on the $[7^-]$ face, and then extend to $M$ to obtain a map $\widetilde{F_0}$.  Specifically, we can choose a disk of radius $1$ inside the $[7^-]$ face and change the map to one defined on three concentric rings: on the outermost ring ($r\in[\frac{2}{3},1]$), we use radial coordinates $(x,r)$ to set
\[\widetilde{F_0}(x,r)=F_0(x,1-3(1-r));\]
on the middle ring ($r\in[\frac{1}{3},\frac{2}{3}]$), the map, depending only on $r$, traces a path from $F_0(0)$ to $y_0$; and on the innermost sub-disk ($r\in[0,\frac{1}{3}]$), we use our fixed representative of $\alpha$.

Now we inductively extend the modification from $F_n$ to $F_{n+1}$.  Suppose we have a map $\widetilde{F_n}$ which differs from $F_n$ on a $1$-disk inside $[7^-]_n$ in the way outlined above.  We choose tubes of thickness $1$ around paths $\gamma_i$ that travel through the padding region $V$ from $[7^-]_n+\mathbf v$ for each translate $F_n+\mathbf v$ in $F_{n+1}$ as well as from $[7^-]_{n+1}$ to some common ball $B$.  On these tubes, we modify the map using the same three-ring method as above: on the outer ring, we compress the existing map; on the middle ring, we use a controlled homotopy from $F_{n+1} \circ \gamma_i$ to $y_0$; and on the inner ring, we project to the cross-section and then map via our fixed representative of $(-1)^n 2^{16n}\alpha$ (on $[7^-]_n$) or $(-1)^{n+1} 2^{16(n+1)}\alpha$ (on $[7^-]_{n+1}$).  As a result, we have a nullhomotopic $C_1$-Lipschitz map $\partial B \to M$, which then admits a $C_2$-Lipschitz nullhomotopy by a compactness argument \cite[Theorem C]{SieW}.

Thus, after performing this operation, we obtain a map $\widetilde{F_{n+1}}:Q_{n+1} \to M$ whose Lipschitz constant is still bounded by a uniform constant and which still has degree $2^{16(n+1)+1}$.

\subsection{Completing the proof}
The rest of the proof follows the same outline as that for Theorem~\ref{main:emb}.  Let $f_n:[-4^n,4^n]^5 \times [-R_n,R_n]^2 \to M$ be the map obtained by composing $\widetilde{F_n}$ with the map identifying opposite faces of $[-4^n,4^n]^5$.  Then each $f_n$ contains $2^{16}$ copies of $f_{n-1}$.  We construct a wrapping map $f:\RR^7 \to M$ as a limit of translates of the $f_n$.

The argument in Section~\ref{sec:ergodic} shows that this $f$ is ergodic. An ergodic map $\R^7\to M$ induces a homomorphism $H^*(M;\RR) \to \Lambda^*\RR^7$ by averaging; by counting the number of copies of $F_0$ that a cube of side length $2\cdot 4^n$ or $2\cdot R_n$ can intersect, one can show that this homomorphism is given by \eqref{eq:cohom-avg}. 

\bibliographystyle{amsplain}
\bibliography{non-formal}
\end{document}